\documentclass[12pt]{amsart}
\usepackage[utf8]{inputenc}

\title[Calder\'on problem with finite measurements]{Improved sample complexity for the Calder\'on problem with finite measurements}
\author[G.~S.~Alberti, N.~Aroua, A.~Felisi, M.~Santacesaria]{Giovanni S.\ Alberti, Nesrine Aroua, Alessandro Felisi, Matteo Santacesaria}
\date{\today}

\usepackage{amsmath, amssymb, amsfonts, amsthm, amsopn}
\usepackage{mathtools}
\usepackage{bbm}
\usepackage{esint}
\usepackage{enumitem}
\usepackage{xcolor}
\usepackage{bookmark}
\usepackage{hyperref}
\allowdisplaybreaks

\calclayout

\numberwithin{equation}{section}

\newtheorem{theorem}{Theorem}[section]
\newtheorem{lemma}[theorem]{Lemma}
\newtheorem{corollary}[theorem]{Corollary}
\newtheorem{proposition}[theorem]{Proposition}
\theoremstyle{definition}
\newtheorem{assumption}[theorem]{Assumption}
\newtheorem{definition}[theorem]{Definition}

\theoremstyle{remark}
\newtheorem{remark}[theorem]{Remark}

\def\bC{\mathbb{C}}

\def\bN{\mathbb{N}}

\def\bR{\mathbb{R}}

\def\cF{\mathcal{F}}

\def\cM{\mathcal{M}}
\def\cN{\mathcal{N}}

\def\cP{\mathcal{P}}

\def\cW{\mathcal{W}}

\def\lc{\left(}
\def\rc{\right)}

\newcommand{\diam}{\mathrm{diam}}
\newcommand{\diff}{\mathrm{d}}

\newcommand{\Span}{\mathrm{span}}
\newcommand{\one}{\mathbbm{1}}

\begin{document}

\begin{abstract}
It is known that the Calder\'on problem is Lipschitz stable for finite-dimensional classes of conductivities, and that stability is preserved when the Neu\-mann-to-Dirichlet map is replaced by finitely many measurements. However, the number of measurements required by the available results is either not quantified, or grows polynomially with the Lipschitz constant $C_{\cM}$ of the full-data problem, which satisfies a stretched-exponential lower bound in the number of unknown parameters. In this work, we consider two settings with deterministic and explicit measurements, given either by a finite number of Fourier modes of the Neumann-to-Dirichlet map or by the complete electrode model. In both cases, we prove that, for conductivities that are known near a real-analytic boundary, Lipschitz stability holds as soon as the number of Fourier modes or electrodes is proportional to $(\log C_{\cM})^{d-1}$, where $d$ is the space dimension. The proof leverages the exponential decay of Steklov eigenfunctions in the interior of the domain. As explicit example, we consider a family of mollified piecewise constant conductivities with $N$ degrees of freedom and show that a number of electrodes that grows polynomially in $N$ is sufficient to preserve Lipschitz stability.
\end{abstract}


\maketitle

\section{Introduction}
\label{sec:intro}

The Calder\'on problem \cite{Cal80} consists of recovering the electrical conductivity $\sigma$ of a body $\Omega\subset\bR^d$, $d\ge 2$, from current and voltage measurements performed on its boundary, and is the mathematical model of electrical impedance tomography (EIT). In the continuum model, the measurements are described by the Neumann-to-Dirichlet (NtD) map
\[
 \Gamma_\sigma\colon g\longmapsto u|_{\partial\Omega},
 \qquad\text{where}\qquad
 \begin{cases}
  -\nabla\cdot(\sigma\nabla u)=0 & \text{in }\Omega,\\
  \sigma\partial_\nu u=g & \text{on }\partial\Omega,
 \end{cases}
\]
and both the applied current $g$ and the boundary voltage $u|_{\partial\Omega}$ are normalized to have zero mean. The inverse problem is to determine $\sigma$ from $\Gamma_\sigma$. This problem is severely ill-posed: under a priori regularity assumptions on $\sigma$, the stability is of logarithmic type \cite{Ale88}, and this is essentially optimal \cite{Man01}.

The stability picture is different if $\sigma$ is a priori known to belong to a finite-dimensional class $\cM$ of conductivities, such as the piecewise constant conductivities on a fixed partition of $\Omega$ \cite{AV05}, or more general finite-dimensional subspaces and manifolds \cite{BF11,ADHGS17,Bou13,beretta2021lipschitz,beretta2022global,aspri2022lipschitz}, or an infinite-dimensional class under very strong smoothness assumptions \cite{GHH26}. For these classes, Lipschitz stability has been established in metrics adapted to the unknown. For suitable classes of conductivities, e.g., piecewise constant on a known partition \cite{AV05}, the estimate controls the \(L^\infty\) distance between conductivities and takes the form
\begin{equation}
\label{eq:intro-full}
 \|\sigma_1-\sigma_2\|_{L^\infty(\Omega)}
 \le C_{\cM}\,
 \|\Gamma_{\sigma_1}-\Gamma_{\sigma_2}\|,
 \qquad \sigma_1,\sigma_2\in\cM,
\end{equation}
for some constant $C_{\cM}>0$, where $\|\cdot\|$ denotes the operator norm from $H^{-1/2}_\diamond(\partial\Omega)$ to $H^{1/2}_\diamond(\partial\Omega)$, and the subscript $\diamond$ stands for zero mean. Moreover, the full NtD map, which corresponds to infinitely many boundary measurements, is not needed if $\sigma$ belongs to a finite dimensional class: Lipschitz stability still holds when $\Gamma_\sigma$ is replaced by a suitable finite-dimensional approximation, such as its projection onto finitely many current patterns \cite{Har19,AS22}, or measurements from sufficiently many electrodes in the complete electrode model (CEM) \cite{Har19}. Related finite-measurement results are given in \cite{AS19,AAS23}.

An important question concerns the \emph{sample complexity} of the problem, namely the number of measurements that are sufficient to guarantee uniqueness and Lipschitz stability. In this perspective, the available results from the literature are not entirely satisfactory. In \cite{Har19}, uniqueness and Lipschitz stability are proved when sufficiently many electrodes are used, but their number is not quantified. In \cite{AS19}, the number of measurements is polynomial in the dimension of the space of unknowns in several examples, but the boundary data depend on the unknown itself. The general theory of \cite{AS22,AAS23} does provide an explicit sufficient number of measurements that are independent of the unknown. For example, on the unit disk, \cite[Example~4]{AS22} gives a sufficient number of Fourier modes polynomial in the Lipschitz constant $C_{\cM}$ of the full-data problem.

The issue is that $C_{\cM}$ is at least exponential in the dimension $N$ of $\cM$. For instance, for piecewise constant conductivities on suitable partitions into $N$ subdomains, it was shown in \cite{Ron06} that
\begin{equation}\label{eq:intro-rondi}
 C_{\cM}\geq c\exp\bigl(c\,N^{1/(2d-1)}\bigr),
\end{equation}
and a similar lower bound holds more generally for $N$-dimensional classes of conductivities -- see Remark~\ref{rem:lower_bound}. As a consequence, the number of measurements provided by these results is at least exponential in the number of unknown parameters.

The main result of this paper is that a number of measurements proportional to $(\log C_{\cM})^{d-1}$ is sufficient.
This improves the dependence of the sufficient number of measurements on $C_{\cM}$ from polynomial to polylogarithmic. In particular, when $C_{\cM}$ is exponential in a power of $N$, a number of measurements that is polynomial in $N$ is enough. To achieve this, we leverage an exponential compressibility property of the Steklov eigenfunctions.

\subsection{Main results}
Let $\Omega\subset\bR^d$, $d\geq 2$, be a bounded domain with real-analytic boundary, let $\Omega_0\Subset\Omega$ be an open set and let $\lambda\in(0,1)$. We set
\[
 L^{\infty}_{\lambda}(\Omega) \coloneqq \{\sigma\in L^{\infty}(\Omega)\colon\ \lambda\leq\sigma\leq\lambda^{-1}\ \text{almost everywhere in }\Omega\},
\]
and we consider sets of conductivities $\cM\subset L^\infty_\lambda(\Omega)$ such that
\begin{equation}\label{eq:intro-support}
 \sigma= 1\ \text{ almost everywhere in }\Omega\setminus\overline{\Omega_0},\qquad\text{for every }\sigma\in\cM,
\end{equation}
namely, the conductivity is constant in a neighbourhood of the boundary. We assume throughout the main results that the full-data Lipschitz stability estimate \eqref{eq:intro-full} holds for some $C_{\cM}\geq 2$.

In our first setting, the measurements are built from the Steklov eigenfunctions of $\Omega$, and we will often refer to those as Fourier modes. Let $0=\mu_0<\mu_1\leq\mu_2\leq\cdots$ be the Steklov eigenvalues of $\Omega$, namely the eigenvalues of the Dirichlet-to-Neumann map $\Lambda_1$ associated to the Laplacian in $\Omega$, and let $(\phi_k)_{k\geq 0}$ be a corresponding orthonormal basis of $L^2(\partial\Omega)$ made of eigenfunctions. For $M\geq 1$, we denote by $P_M$ the orthogonal projection onto $\Span\{\phi_1,\dots,\phi_M\}$. The operator $P_M\Gamma_\sigma P_M$ is represented by the symmetric matrix $\bigl(\langle\phi_j,\Gamma_\sigma\phi_k\rangle\bigr)_{j,k=1}^M$, where $\langle\cdot,\cdot\rangle$ denotes the inner product of $L^2(\partial\Omega)$. Experimentally, this corresponds to applying the $M$ current patterns $\phi_1,\dots,\phi_M$ and to measuring the first $M$ Steklov coefficients of the resulting boundary voltages.

\begin{theorem}\label{thm:steklov}
Let $\Omega\subset\bR^d$, $d\geq 2$, be a bounded domain with real-analytic boundary, let $\Omega_0\Subset\Omega$ be an open set and let $\lambda\in(0,1)$. Let $\cM\subset L^\infty_\lambda(\Omega)$ satisfy \eqref{eq:intro-support} and \eqref{eq:intro-full} for some $C_{\cM}\geq 2$. There exists a constant $C>0$, depending only on $\Omega$, $\Omega_0$ and $\lambda$, such that, if
\begin{equation}\label{eq:Mestimate}
 M\geq C\lc\log C_{\cM}\rc^{d-1},
\end{equation}
then
\begin{equation}\label{eq:ntd_projection}
 \|\Gamma_{\sigma_1}-\Gamma_{\sigma_2}\|
 \leq 2\,\|P_M\lc \Gamma_{\sigma_1}-\Gamma_{\sigma_2}\rc P_M\|,\qquad \sigma_1,\sigma_2\in\cM,
\end{equation}
and therefore
\begin{equation}\label{eq:first_finmeas}
 \|\sigma_1-\sigma_2\|_{L^{\infty}(\Omega)} \leq
 2\,C_{\cM}\, \|P_M \lc \Gamma_{\sigma_1}-\Gamma_{\sigma_2} \rc P_M\|,\qquad \sigma_1,\sigma_2\in\cM.
\end{equation}
In particular, $P_M\Gamma_\sigma P_M$ uniquely determines $\sigma\in\cM$.
\end{theorem}

Thus, $M\asymp(\log C_{\cM})^{d-1}$ explicit and deterministic current patterns, which do not depend on the unknown, are enough to preserve the Lipschitz stability of the full-data problem, with the same constant up to a factor $2$. By comparison, the number of current patterns required in \cite[Example~4]{AS22} is polynomial in $C_{\cM}$.

Our second main result concerns the complete electrode model \cite{SCI92}, which is an accurate model for real EIT measurements. Here, the currents are injected through $m$ electrodes $e_1,\dots,e_m\subset\partial\Omega$ with contact impedances $z_1,\dots,z_m$, and the corresponding voltages are measured on the same electrodes. All possible measurements are encoded in the resistance matrix $R_\sigma\in\bR^{m\times m}$; the precise definitions are given in Section~\ref{sec:cem}.

\begin{theorem}\label{thm:cem}
Let $\Omega$, $\Omega_0$, $\lambda$ and $\cM$ be as in Theorem~\ref{thm:steklov}. Consider the complete electrode model with electrodes of diameter at most $h$, and assume that the electrode configuration satisfies Assumption~\ref{ass:electrodes} with parameters $Z$, $\theta$ and $\eta$. There exist constants $c,C>0$, depending only on $\Omega$, $\Omega_0$, $\lambda$, $Z$, $\theta$ and $\eta$, such that, if
\begin{equation}\label{eq:hestimate}
 h \leq c\lc\log C_{\cM}\rc^{-1},
\end{equation}
then
\begin{equation}\label{eq:second_finmeas}
 \|\sigma_1-\sigma_2\|_{L^{\infty}(\Omega)} \leq
 C\, C_{\cM} \log(C_{\cM})\, \|R_{\sigma_1}-R_{\sigma_2}\|,\qquad \sigma_1,\sigma_2\in\cM,
\end{equation}
where $\|\cdot\|$ denotes the operator norm with respect to the weighted Euclidean norm \eqref{eq:weighted_norm} on $\bR^m$. In particular, $R_\sigma$ uniquely determines $\sigma\in\cM$.
\end{theorem}

For quasi-uniform electrode configurations, condition \eqref{eq:hestimate} corresponds to a number of electrodes $m\asymp(\log C_{\cM})^{d-1}$ (see Remark~\ref{rem:electrodes}), which is of the same order as the number of Steklov modes in Theorem~\ref{thm:steklov}.

To the best of our knowledge, the only available result requiring fewer measurements, among those in which the measurements do not depend on the unknown, is the recent work \cite{APSS26}, where it is shown that, for an $N$-dimensional analytic model class, $2N+1$ random scalar measurements determine the unknown uniquely, almost surely (see also \cite{Son02}). However, this is a unique identifiability result, without any stability estimate, and it holds almost surely with respect to the random choice of the measurements. In contrast, Theorems~\ref{thm:steklov} and~\ref{thm:cem} provide Lipschitz stability, with an explicit control of the constant, and the measurements are deterministic and motivated by real models such as the complete electrode model.

\medskip
\noindent\emph{An explicit example.} 
We now give an example in which the number of measurements can be estimated explicitly in terms of the number of unknown parameters. Consider a family of mollified piecewise constant conductivities with $N$ unknown coefficients. Let \(Q_0=[-\ell_0/2,\ell_0/2]^d\subset\Omega_0\) be a closed cube of side $\ell_0$, and let $\chi\in C^\infty_c\bigl((-\tfrac12,\tfrac12)^d\bigr)$ be such that $0\leq\chi\leq 1$ and $\max\chi=1$. Given $n\in\bN$, we divide $Q_0$ into $N=n^d$ congruent closed cubes $Q_1,\dots,Q_N$ of side $\ell_0/n$, with centers $x_1,\dots,x_N$, and we let
\begin{equation}\label{eq:example_class}
 \cM_N\coloneqq\Bigl\{1+\sum_{i=1}^N c_i\,\chi_i\colon\ c\in[\lambda-1,\lambda^{-1}-1]^N\Bigr\},
 \qquad \chi_i(x)\coloneqq\chi\Bigl(\frac{n(x-x_i)}{\ell_0}\Bigr).
\end{equation}
If $\chi=1$ in $[-\frac{1-\varrho}{2},\frac{1-\varrho}{2}]^d$ for a small $\varrho\in(0,1)$, the elements of $\cM_N$ are mollified versions of the piecewise constant conductivities $1+\sum_i c_i\one_{Q_i}$, with which they coincide outside thin layers around the interfaces between the cells.

\begin{theorem}
\label{thm:example}
Let $d\geq 3$, let $\Omega$, $\Omega_0$ and $\lambda$ be as in Theorem~\ref{thm:steklov}, and let $\cM_N$ be defined by \eqref{eq:example_class}. Set
\begin{equation}
\label{eq:beta_gammad_def}
    \beta\coloneqq\frac{d^2+4d+8}{8},\qquad
    \gamma_d\coloneqq\frac{2\beta(d-1)}{d}=\frac{(d-1)(d^2+4d+8)}{4d}.
\end{equation}
There exist constants $c,C>0$, independent of $N$, such that the following holds.
\begin{enumerate}[label=\textup{(\roman*)}]
 \item The Lipschitz stability estimate \eqref{eq:intro-full} holds for $\cM=\cM_N$ with $C_{\cM_N}=\exp\bigl(CN^{2\beta/d}\bigr)$.
 \item If $$M\geq CN^{\gamma_d},$$ then \eqref{eq:first_finmeas} holds for $\cM=\cM_N$.
 \item In the setting of Theorem~\ref{thm:cem}, if $h\leq cN^{-2\beta/d}$, then
 \[
  \|\sigma_1-\sigma_2\|_{L^{\infty}(\Omega)} \leq \exp\bigl(CN^{2\beta/d}\bigr)\, \|R_{\sigma_1}-R_{\sigma_2}\|,\qquad \sigma_1,\sigma_2\in\cM_N.
 \]
In particular, for quasi-uniform configurations with \(h\asymp N^{-2\beta/d}\) satisfying the above bound, the number of electrodes is \[m\asymp N^{\gamma_d}.\]
\end{enumerate}
\end{theorem}

In dimension $d=3$ we have $\gamma_3=29/6$. Therefore, in three dimensions, a number of Steklov modes, or electrodes, proportional to $N^{29/6}$ are sufficient for the Lipschitz stable recovery of the $N$ unknown coefficients. For comparison, the approach of \cite{AS22} would require a number of measurements polynomial in $C_{\cM_N}$, which is exponential in a power of $N$ by Remark~\ref{rem:lower_bound}. A necessary lower bound on $M$ follows from dimension counting. Since $P_M\Gamma_\sigma P_M$ is represented by a symmetric $M\times M$ matrix, injectivity on $\cM_N$ requires $M(M+1)/2\geq N$. We do not expect the exponent $\gamma_d$ to be optimal: it reflects the available upper bound on $C_{\cM_N}$.

Theorem~\ref{thm:example} is a consequence of a more general result on the dependence of the Lipschitz constant $C_{\cM}$ in \eqref{eq:intro-full} on the resolution $K$ of the conductivities in a generic class $\cM$, together with the resolution of their pairwise differences -- see Theorem~\ref{thm:smooth} and Corollary~\ref{cor:smooth} in Section~\ref{sec:smooth}. The proof of this stability estimate follows an approach similar to the classical derivation of logarithmic stability estimates \cite{Ale88}, based on CGO solutions \cite{SU87}, with a careful tracking of the dependence on $K$, and is also partly inspired by the strategy of Alessandrini and Vessella \cite[Theorem~A]{AV05}. We also investigate quantitatively the relation between the degrees of freedom $N$ of $\cM$ and the corresponding resolution parameter $K$ -- see Proposition~\ref{prop:box_dimension}.

\subsection{Main ideas}
We follow the general strategy of \cite{AS22}: the full data are approximated by finitely many measurements, and the full-data Lipschitz estimate \eqref{eq:intro-full} is used to absorb the approximation error. The key new ingredient is the following \emph{exponential compressibility} estimate for differences of NtD maps (Proposition~\ref{prop:exp_compressibility}): if $\sigma_1,\sigma_2\in L^\infty_\lambda(\Omega)$ are equal to $1$ in $\Omega\setminus\overline{\Omega_0}$, then
\begin{equation}\label{eq:intro-compress}
 \|(\Gamma_{\sigma_1}-\Gamma_{\sigma_2})(I-P_M)\|\leq C\exp\bigl(-cM^{1/(d-1)}\bigr)\,\|\sigma_1-\sigma_2\|_{L^{\infty}(\Omega)}.
\end{equation}
In other words, up to an exponentially small error, the difference of two NtD maps only acts on the first few Steklov modes. This is a consequence of two facts: the harmonic extensions of the Steklov eigenfunctions decay exponentially, with respect to the eigenvalue, in the interior of a domain with real-analytic boundary \cite{GT19}, and the Steklov eigenvalues satisfy the Weyl law $\mu_k\asymp k^{1/(d-1)}$ \cite{GP17}. Estimate \eqref{eq:intro-compress} implies that the relative error with respect to the difference of conductivities can be absorbed in the LHS of \eqref{eq:intro-full} as soon as $\exp(cM^{1/(d-1)})\gtrsim C_{\cM}$: this explains condition \eqref{eq:Mestimate}.

Strong compression properties of boundary maps are precisely the mechanism used by Mandache \cite{Man01} and by Koch, R\"uland and Salo \cite{KRS21} (see also \cite{isaev2013exponential}) to establish the exponential instability of the Calder\'on problem. Here, this mechanism is turned into an advantage: once a Lipschitz stable class has been fixed, the same property shows that few boundary modes carry all the relevant information. The relation between strong interior decay of boundary modes and the sample complexity for the Calderón problem has also been outlined in \cite{GIN90,DCR21}.

The passage to electrodes requires a control of the difference between the ideal current patterns and the currents that are actually injected through the electrodes. An Alessandrini-type identity for the CEM gives the factorization
\begin{equation}\label{eq:intro-factorization}
 R_{\sigma_1}-R_{\sigma_2}
 =A_{\sigma_1}^*(\Gamma_{\sigma_1}-\Gamma_{\sigma_2})A_{\sigma_2},
\end{equation}
where the operator $A_\sigma$ maps the applied electrode currents to the corresponding boundary current density (Proposition~\ref{prop:cem_identity}). This factorization allows us to control the electrode approximation error in terms of the difference of the continuum NtD maps. Here, we rely crucially on a second property of Steklov eigenfunctions: being the eigenfunctions of a first-order elliptic pseudodifferential operator \cite{LU89}, their eigenvalues characterize the Sobolev norms on $\partial\Omega$, so that the first $M$ modes satisfy the inverse inequality $\|P_Mg\|_{L^2(\partial\Omega)}\leq\mu_M^{1/2}\|g\|_{H^{-1/2}(\partial\Omega)}$. Together with the approximation properties of the CEM \cite{Hyv04,LHH08,Hyv09,FR24}, which yield an error of order $h^{1/2}$ from $L^2(\partial\Omega)$ to $H^{-1/2}(\partial\Omega)$, this shows that the first $M$ Steklov modes are resolved by electrodes of size $h\lesssim \mu_M^{-1}\asymp M^{-1/(d-1)}$, which gives condition \eqref{eq:hestimate}.

\subsection{Related work}\label{sec:intro:literature}

\noindent\emph{Stability and a priori information.}
Global uniqueness for the full-data conductivity problem was first proved by Sylvester and Uhlmann \cite{SU87} for smooth conductivities in dimensions $d\ge3$; the regularity assumptions were subsequently weakened in \cite{HT13,Hab15,CR16,chen2026determining}. In two dimensions, Nachman \cite{Nach96} established uniqueness and reconstruction under regularity assumptions, and Astala and P\"aiv\"arinta \cite{AP06} treated bounded measurable conductivities.

Concerning stability, Alessandrini \cite{Ale88} established a logarithmic stability estimate for $d\geq 3$. A similar estimate was obtained by Barcel\'o, Faraco and Ruiz \cite{BFR07} in two dimensions for H\"older continuous conductivities and improved in \cite{clop2010,faraco2018characterization}. Mandache \cite{Man01} showed that this type of stability is essentially optimal for general admissible classes.

Under additional a priori assumptions, however, Lipschitz stability can be obtained. Alessandrini and Vessella \cite{AV05} proved such estimates for piecewise constant conductivities on a fixed partition. Related Lipschitz estimates concern piecewise constant complex admittivities \cite{BF11}, piecewise linear conductivities \cite{ADHGS17}, and piecewise linear Schr\"odinger potentials \cite{ADHGS18}. In a distinct geometric setting, Bacchelli and Vessella \cite{BV06} studied an inverse boundary problem with an unknown polygonal boundary portion. An abstract approach to Lipschitz stability for finite-dimensional inverse problems was developed by Bourgeois \cite{Bou13}. More recently, Garde, Hirvensalo and Hyv\"onen \cite{GHH26} established Lipschitz stability for certain infinite-dimensional classes of conductivities on the unit ball. Liimatainen, Salo and Trad \cite{LST26} obtained improved stability estimates for low Fourier modes of potentials, including Lipschitz stability for bandlimited potential differences at sufficiently high frequencies.

The dependence of the Lipschitz stability constant on the number of unknown parameters has also been investigated. Rondi \cite{Ron06} showed that, for suitable partitions with $N$ unknown conductivity values, the Lipschitz stability constant in the result of Alessandrini and Vessella \cite{AV05} necessarily satisfies \eqref{eq:intro-rondi}. Thus, although Lipschitz stability holds for each fixed admissible class, the corresponding constant grows at least exponentially in a power of the number of unknowns. Similar lower bounds were obtained for piecewise constant Schr\"odinger potentials \cite{BDHQ13} and for the fractional Calder\'on problem \cite{RS19}. On the other hand, Beretta, de Hoop, Faucher and Scherzer \cite{BDHFS16} established an explicit exponential upper bound for the Lipschitz stability constant in an inverse boundary value problem for the Helmholtz equation with piecewise constant coefficients: for $d=3$ and uniform cubical partitions of $\Omega$, their result yields $C_N\leq\exp(CN^{4/7})$.

\medskip
\noindent\emph{Finite measurements.} 
Several uniqueness results have been established in the literature for the recovery of a conductivity from a single applied current and the corresponding full boundary potential.
Earlier uniqueness results for the Calder\'on problem from one or two boundary experiments concerned inclusions with special geometries
\cite{AI96,AIP95,BFS94,FI89,Han24,KS99,Seo95}. Recent results have considered the case of a random single measurement \cite{Har26,ASimS26}.

Other works have studied uniqueness and stability from finitely many scalar measurements. Alberti and Santacesaria \cite{AS19} established uniqueness, Lipschitz stability and reconstruction from finitely many boundary measurements for Schr\"odinger potentials belonging to a known finite-dimensional subspace, and applied their results to the Calder\'on problem. They also obtained explicit bounds on the number of measurements for several finite-dimensional spaces, including bandlimited and piecewise constant potentials. However, the boundary input data used in their construction depend on the unknown potential. This limitation was addressed in \cite{ASind}, where a local Lipschitz stability result with boundary inputs independent of the unknown was established.

A more general framework was developed in \cite{AS22}, where it was shown that full-data Lipschitz stability is preserved under suitable finite-dimensional approximations of the measurements. These results also provide a globally convergent reconstruction algorithm and apply to several inverse problems, including electrical impedance tomography and inverse scattering. This framework was further extended to inverse problems on low-dimensional manifolds in \cite{AAS23}.

Lipschitz stability under finite-dimensional assumptions on the unknowns or on the data has also been investigated for other inverse problems. Ganesh, Hawkins and Volkov \cite{ganesh2026machine} proved Lipschitz stability for the inverse of parameter-dependent compact linear operators restricted to finite-dimensional spectral subspaces, with application to inverse scattering. Assylbekov \cite{Ass26} established Lipschitz stability and reconstruction results for the geodesic ray transform using finitely many local averages of the data.

For the Calder\'on problem, Harrach \cite{Har23} showed that the reconstruction of piecewise constant conductivities on a known partition, with prescribed conductivity bounds, can be formulated as a convex semidefinite optimization problem, also from sufficiently many Galerkin measurements. Garde \cite{Gar26} developed a reconstruction method for piecewise constant conductivities on a known partition using finitely many partial boundary measurements. More recently, Alberti, Poletti, Sanna and Santacesaria \cite{APSS26} proved that $2N+1$ random scalar measurements suffice for almost-sure uniqueness on an $N$-dimensional analytic model class, under suitable assumptions. In a related work, C\^arstea \cite{Car26} obtained H\"older stability from finitely many measurements for finite-dimensional analytic inverse problems on compact parameter sets.

\medskip
\noindent\emph{Electrode models.}
Somersalo, Cheney and Isaacson \cite{SCI92} established the variational theory of the CEM. Hyv\"onen \cite{Hyv04,Hyv09} established approximation results relating electrode measurements to the continuum boundary operators, while Lechleiter, Hyv\"onen and Hakula \cite{LHH08} investigated the factorization method for the CEM. Lechleiter and Rieder \cite{LR08} proved injectivity of the linearized electrode measurement map on suitable finite-dimensional conductivity spaces. Harrach \cite{Har19} established uniqueness and Lipschitz stability for finite-dimensional classes of piecewise analytic conductivities using sufficiently many electrodes; for a related inverse Robin transmission problem, a numerically verifiable criterion to determine the required number of electrodes was given in \cite{BH25}. More recently, Felisi and Rondi \cite{FR24} studied full discretization and regularization for the Calder\'on problem, including the discretization of boundary measurements through the CEM. Unlike the qualitative sufficiently-many-electrodes condition in \cite{Har19}, our CEM result quantifies the electrode resolution needed to preserve stability on a prescribed admissible class of conductivities.

\subsection{Discussion and outlook}
We discuss here some additional features of our approach and potential directions for future research.
\begin{itemize}
 \item Exponential compressibility plays two roles in the Calder\'on problem. On large admissible classes (e.g., balls in Sobolev spaces), it is the mechanism behind logarithmic instability estimates \cite{Man01,isaev2013exponential,KRS21}. On a class $\cM$ for which full-data Lipschitz stability holds, we show that the same compression property allows us to determine how many Fourier modes suffice to preserve stability; see the proof of Theorem~\ref{thm:steklov}. In particular, even when $C_{\cM}$ grows exponentially in a power of the resolution parameter, a polynomial number of Fourier modes suffices. Combined with a dimension counting argument, the same property also gives a lower bound for $C_{\cM}$ in terms of the dimension of $\cM$ (Remark~\ref{rem:lower_bound}). This argument suggests a route to quantitative finite-measurement estimates for other severely ill-posed inverse problems for which exponential compressibility is known to hold. Its application requires both a Lipschitz estimate on the prescribed class and a compression estimate for differences of forward data that is uniform relative to the distance between the unknowns.
 \item For the family $\cM_N$ of mollified piecewise constant conductivities, our results show that a number of Steklov modes, or of electrodes, of the order of $N^{\gamma_d}$ is sufficient, where $\gamma_d$ is as in \eqref{eq:beta_gammad_def}. The optimal dependence on $N$ remains open. The exponent combines the upper bound on the full-data Lipschitz constant for the smooth admissible class with the boundary resolution needed to retain stability. A sharper estimate of $C_{\cM_N}$ that exploits the geometry of the family would therefore improve the number of measurements directly.
 \item The analyticity assumption on $\partial\Omega$ enters through the choice of the Steklov eigenfunctions. Their harmonic extensions decay exponentially in the interior of an analytic domain \cite{GT19}, while their eigenvalues control the boundary Sobolev norms of linear combinations of the first $M$ modes. The first property yields the continuum truncation estimate, while the second controls the error incurred when the retained current patterns are realized by electrodes. On domains that are only smooth, exponential interior decay may fail: an unpublished recent AI-generated counterexample indicates that this is the case for suitable smooth planar domains.\footnote{See the counterexample submitted by Siavash Sadeghi and the review for target~024, \url{https://github.com/MColbrook/AIM/blob/main/research/solution_reviews/2026-10-02/024-review.md}.}

 For continuum measurements, one can instead choose current patterns adap-\allowbreak ted to the reference conductivity. On a Lipschitz domain, when all admissible conductivities agree in a fixed boundary collar with a common, possibly rough, uniformly elliptic conductivity, the compression arguments of \cite{KRS21} yield an orthonormal system of modes through the singular value decomposition of the boundary-to-interior solution operator. Truncation in these modes gives an analogue of Theorem~\ref{thm:steklov}, with a rate determined by the singular value decay. Extending the electrode estimate to this setting requires a quantitative control of how well electrode currents approximate linear combinations of the retained modes. Establishing such a control for rough reference conductivities and Lipschitz boundaries, and removing the assumption that the conductivity is known in a boundary collar, remain open questions.
\end{itemize}

\subsection{Organization of the paper}
In Section~\ref{sec:prelim} we fix notation and collect the properties of the Steklov eigenfunctions that are used in the paper. In Section~\ref{sec:steklov} we prove the exponential compressibility estimate \eqref{eq:intro-compress} and Theorem~\ref{thm:steklov}. Section~\ref{sec:cem} is devoted to the complete electrode model and to the proof of Theorem~\ref{thm:cem}. In Section~\ref{sec:smooth} we prove the quantitative Lipschitz stability estimate for smooth classes of conductivities, and in Section~\ref{sec:example} we discuss the example and prove Theorem~\ref{thm:example}.

\section{Setting and preliminaries}
\label{sec:prelim}

\subsection{Notation and boundary maps}
Throughout the paper, with the exception of Section~\ref{sec:smooth}, $\Omega\subset\bR^d$, $d\geq 2$, is a bounded domain (i.e., a bounded, open and connected set) with real-analytic boundary, $\Omega_0\Subset\Omega$ is an open set and $\lambda\in(0,1)$. We denote by $|S|$ the Lebesgue measure of $S\subset\bR^d$ or the surface measure of $S\subset\partial\Omega$. The symbols $C$ and $c$ denote positive constants, whose values may change from line to line; we write $A\lesssim B$ if $A\leq CB$, and $A\asymp B$ if $A\lesssim B$ and $B\lesssim A$, where the constants depend only on the quantities specified in each statement.

We denote by $\langle\cdot,\cdot\rangle$ the duality pairing between $H^{-s}(\partial\Omega)$ and $H^{s}(\partial\Omega)$, which extends the inner product of $L^2(\partial\Omega)$, and for $s\in\bR$ we set
\begin{align*}
 H^{s}_{\diamond}(\partial\Omega) \coloneqq
 \{g\in H^{s}(\partial\Omega)\colon\ \langle g,1 \rangle=0\},\qquad
 L^2_{\diamond}(\partial\Omega) \coloneqq H^{0}_{\diamond}(\partial\Omega).
\end{align*}
Given $\sigma\in L^{\infty}_{\lambda}(\Omega)$ and $f\in H^{1/2}(\partial\Omega)$, we denote by $u_{\sigma}^f\in H^1(\Omega)$ the unique weak solution to
\begin{align*}
\begin{cases}
 -\nabla\cdot(\sigma\nabla{u}) = 0 & \text{in $\Omega$},\\
 u=f & \text{on $\partial\Omega$}.
\end{cases}
\end{align*}
The \textit{Dirichlet-to-Neumann map} (DtN) $\Lambda_{\sigma}\colon H^{1/2}(\partial\Omega)\rightarrow H^{-1/2}(\partial\Omega)$ is defined by
\begin{align*}
 \langle\Lambda_{\sigma}f,\varphi\rangle \coloneqq \int_\Omega\sigma\nabla u_{\sigma}^f\cdot\nabla v,\qquad \varphi\in H^{1/2}(\partial\Omega),
\end{align*}
where $v\in H^1(\Omega)$ is any function such that $v|_{\partial\Omega}=\varphi$, so that formally $\Lambda_{\sigma}f = \sigma\partial_{\nu}u_{\sigma}^f|_{\partial\Omega}$.

Given $\sigma\in L^{\infty}_{\lambda}(\Omega)$ and $g\in H^{-1/2}_{\diamond}(\partial\Omega)$, we denote by $\cN_{\sigma}[g]\in H^1(\Omega)$ the unique weak solution to
\begin{align*}
\begin{cases}
 -\nabla\cdot(\sigma\nabla{u}) = 0 & \text{in $\Omega$},\\
 \sigma\partial_{\nu}u = g & \text{on $\partial\Omega$},\\
 \int_{\partial\Omega} u = 0,
\end{cases}
\end{align*}
namely, the unique $u\in H^1(\Omega)$ with $\int_{\partial\Omega}u=0$ such that
\begin{equation}\label{eq:neumann_weak}
 \int_\Omega\sigma\nabla u\cdot\nabla v=\langle g,v|_{\partial\Omega}\rangle,\qquad v\in H^1(\Omega).
\end{equation}
We have
\begin{equation}\label{eq:neumann_bound}
 \|\cN_{\sigma}[g]\|_{H^1(\Omega)}\leq C\|g\|_{H^{-1/2}(\partial\Omega)},
\end{equation}
where $C$ depends only on $\Omega$ and $\lambda$. The \textit{Neumann-to-Dirichlet map} (NtD) is defined by
\begin{align*}
 \Gamma_{\sigma}\colon H^{-1/2}_{\diamond}(\partial\Omega)\rightarrow H^{1/2}_{\diamond}(\partial\Omega),\qquad
 \Gamma_{\sigma}[g] \coloneqq \cN_{\sigma}[g]|_{\partial\Omega}.
\end{align*}
We also recall Alessandrini's identity for NtD maps:
\begin{equation}\label{eq:alessandrini_ntd}
 \langle g_1,(\Gamma_{\sigma_2}-\Gamma_{\sigma_1})g_2\rangle
 =\int_\Omega(\sigma_1-\sigma_2)\nabla\cN_{\sigma_1}[g_1]\cdot\nabla\cN_{\sigma_2}[g_2].
\end{equation}

\subsection{Steklov eigenfunctions and Sobolev norms on the boundary}
The DtN map $\Lambda_1$ is a nonnegative self-adjoint operator in $L^2(\partial\Omega)$ with compact resolvent. Its eigenvalues are the \textit{Steklov eigenvalues} of $\Omega$, which we denote by
\[
 0=\mu_0<\mu_1\leq\mu_2\leq\cdots\to+\infty,
\]
and we fix a corresponding orthonormal basis $(\phi_k)_{k\geq 0}$ of $L^2(\partial\Omega)$ made of real-valued eigenfunctions, so that $\Lambda_1\phi_k=\mu_k\phi_k$. Since $\Omega$ is connected, the kernel of $\Lambda_1$ consists of the constant functions: thus $\phi_0\equiv|\partial\Omega|^{-1/2}$ and $\phi_k\in L^2_\diamond(\partial\Omega)$ for $k\geq 1$. The functions $\phi_k$ are smooth, and their harmonic extensions $u_k\coloneqq u_1^{\phi_k}$ are the \textit{Steklov eigenfunctions}: they satisfy
\begin{align*}
\begin{cases}
    -\Delta{u_k}=0 & \text{in $\Omega$},\\
    \partial_{\nu}u_k = \mu_k u_k & \text{on $\partial\Omega$}.
\end{cases}
\end{align*}
In particular,
\begin{equation}\label{eq:neumann_steklov}
 \cN_1[\phi_k]=\mu_k^{-1}u_k,\qquad k\geq 1.
\end{equation}
The two key properties of the Steklov eigenfunctions and eigenvalues that we need are the following.

\begin{proposition}[Interior decay of Steklov eigenfunctions]
\label{prop:interior_decay_steklov}
Let $\Omega'\Subset\Omega$. There exist constants $C,c>0$, depending only on $\Omega$ and $\Omega'$, such that
\begin{align*}
 \sup_{x\in\Omega'}|u_k(x)| \leq C\exp(-c\, \mu_k),\qquad k\geq 1.
\end{align*}
\end{proposition}
\begin{proof}
By \cite[Theorem~1 and Remark~1.1]{GT19}, the estimate holds for all sufficiently large $k$. For the finitely many remaining values of $k$, it follows from the maximum principle, since $\sup_\Omega|u_k|\leq\|\phi_k\|_{L^\infty(\partial\Omega)}<+\infty$, after possibly increasing $C$.
\end{proof}

\begin{proposition}[Weyl's law for Steklov eigenvalues]
\label{prop:asymptotics_steklov}
There exist constants $C,c>0$, depending only on $\Omega$, such that
\begin{align*}
 c\,k^{1/(d-1)}\leq \mu_k \leq C\,k^{1/(d-1)},\qquad k\geq 1.
\end{align*}
\end{proposition}
\begin{proof}
By \cite[formula (2.1.1)]{GP17}, we have $\mu_k=2\pi\bigl(k/(\omega_{d-1}|\partial\Omega|)\bigr)^{1/(d-1)}+O(1)$ as $k\to+\infty$, where $\omega_{d-1}$ is the volume of the unit ball of $\bR^{d-1}$. The claim follows, since $\mu_k>0$ for every $k\geq 1$.
\end{proof}

The operator $\Lambda_1$ can be used to define equivalent Sobolev norms on the boundary, as the next result shows.
\begin{lemma}[Equivalent norms]
\label{lemma:equivalent_norms}
For every $s\in\bR$ there exist constants $C,c>0$, depending only on $\Omega$ and $s$, such that
\begin{align*}
 c\,\|f\|_{H^{s}(\partial\Omega)}^2 \leq
 \sum_{k\geq 1} \mu_k^{2s}\, |\langle f,\phi_k\rangle|^2
 \leq C\,\|f\|_{H^{s}(\partial\Omega)}^2,\qquad f\in H^{s}_{\diamond}(\partial\Omega).
\end{align*}
\end{lemma}
\begin{proof}
Since $\partial\Omega$ is smooth, $\Lambda_1$ is a classical pseudodifferential operator of order $1$ on the closed manifold $\partial\Omega$, with principal symbol $|\xi|_g$, where $g$ is the metric induced on $\partial\Omega$ by the Euclidean metric \cite{LU89}; in particular, it is elliptic. Let $\Pi_0f\coloneqq\langle f,\phi_0\rangle\phi_0$ be the orthogonal projection onto the constants, which is a smoothing operator. Then $\cP\coloneqq\Lambda_1+\Pi_0$ is a positive, self-adjoint and elliptic classical pseudodifferential operator of order $1$, and we have $\cP\phi_0=\phi_0$ and $\cP\phi_k=\mu_k\phi_k$ for $k\geq 1$. By the functional calculus for these operators \cite{See67}, \cite[Theorem~4.3.1]{Sog17}, for every $s\in\bR$ the power $\cP^s$ is a pseudodifferential operator of order $s$. As a consequence, $\cP^s$ is bounded from $H^s(\partial\Omega)$ into $L^2(\partial\Omega)$, and $\cP^{-s}$ is bounded from $L^2(\partial\Omega)$ into $H^s(\partial\Omega)$. Since $\cP^{-s}\cP^s$ is the identity, we obtain
\[
 \|f\|_{H^s(\partial\Omega)}\asymp\|\cP^sf\|_{L^2(\partial\Omega)},\qquad f\in H^s(\partial\Omega).
\]
Finally, for $f\in H^s_\diamond(\partial\Omega)$ we have $\langle\cP^sf,\phi_0\rangle=\langle f,\phi_0\rangle=0$ and $\langle\cP^sf,\phi_k\rangle=\mu_k^s\langle f,\phi_k\rangle$ for $k\geq 1$, and so $\|\cP^sf\|_{L^2(\partial\Omega)}^2=\sum_{k\geq 1}\mu_k^{2s}|\langle f,\phi_k\rangle|^2$ by Parseval's identity.
\end{proof}

From now on, for $s\in\bR$ we endow $H^s_\diamond(\partial\Omega)$ with the inner product and with the norm
\begin{equation}
\label{eq:steklov_norm}
 (f_1,f_2)_{H^{s}_\diamond} \coloneqq \sum_{k\geq 1} \mu_k^{2s}\, \langle f_1,\phi_k\rangle\, \langle f_2,\phi_k\rangle,
 \qquad
 \|f\|_{H^s_\diamond}\coloneqq (f,f)_{H^{s}_\diamond}^{1/2},
\end{equation}
which are equivalent to the standard ones by Lemma~\ref{lemma:equivalent_norms}; for $s=0$ this is the inner product of $L^2(\partial\Omega)$.

With respect to the inner product \eqref{eq:steklov_norm}, the family $(\mu_k^{-s}\phi_k)_{k\geq 1}$ is an orthonormal basis of $H^s_\diamond(\partial\Omega)$. For $M\geq 1$ and $f\in H^s_\diamond(\partial\Omega)$, we set
\[
 P_Mf\coloneqq\sum_{k=1}^M\langle f,\phi_k\rangle\,\phi_k,
\]
and $P_0\coloneqq 0$. We collect in the next lemma some elementary properties, which follow immediately from \eqref{eq:steklov_norm}.

\begin{lemma}\label{lemma:PM}
The following properties hold true.
\begin{enumerate}[label=\textup{(\roman*)}]
 \item For every $s\in\bR$ and $g\in H^{-s}_\diamond(\partial\Omega)$ we have
 \[
  \|g\|_{H^{-s}_\diamond}=\sup\bigl\{\langle g,f\rangle\colon\ f\in H^s_\diamond(\partial\Omega),\ \|f\|_{H^s_\diamond}\leq 1\bigr\}.
 \]
 In particular, if $s,t\in\bR$ and $T\colon H^{s}_\diamond(\partial\Omega)\to H^{t}_\diamond(\partial\Omega)$ is a bounded operator, then its dual $T^*\colon H^{-t}_\diamond(\partial\Omega)\to H^{-s}_\diamond(\partial\Omega)$, defined by $\langle T^*g,f\rangle=\langle g,Tf\rangle$, satisfies $\|T^*\|_{H^{-t}_\diamond\to H^{-s}_\diamond}=\|T\|_{H^{s}_\diamond\to H^{t}_\diamond}$.
 \item For every $s\in\bR$ and $M\geq 0$, the operators $P_M$ and $I-P_M$ are orthogonal projections in $H^s_\diamond(\partial\Omega)$.
 \item For every $M\geq 1$ we have
 \[
  \|P_M\|_{H^{-1/2}_\diamond\to L^2_\diamond}=\|P_M\|_{L^2_\diamond\to H^{1/2}_\diamond}=\mu_M^{1/2}.
 \]
\end{enumerate}
\end{lemma}

Finally, we recall that, by \eqref{eq:neumann_bound} and \eqref{eq:alessandrini_ntd}, the forward map $\sigma\mapsto \Gamma_{\sigma}$ is Lipschitz continuous, namely
\begin{equation}\label{eq:ntd_lip}
 \|\Gamma_{\sigma_1}-\Gamma_{\sigma_2}\|_{H^{-1/2}_\diamond\to H^{1/2}_\diamond}\leq C\,\|\sigma_1-\sigma_2\|_{L^\infty(\Omega)},\qquad\sigma_1,\sigma_2\in L^\infty_\lambda(\Omega),
\end{equation}
where $C$ depends only on $\Omega$ and $\lambda$.

\section{Exponential compressibility and Steklov measurements}
\label{sec:steklov}

We begin with the compressibility estimate stated in \eqref{eq:intro-compress}.
\begin{proposition}[Exponential compressibility]
\label{prop:exp_compressibility}
Let $\sigma_1,\sigma_2\in L^{\infty}_{\lambda}(\Omega)$ be such that
\begin{align*}
 \sigma_1=\sigma_2= 1\quad\text{almost everywhere in }\Omega\setminus\overline{\Omega_0}.
\end{align*}
Then, for every integer $M\geq 0$,
\begin{align*}
 \|(\Gamma_{\sigma_1}-\Gamma_{\sigma_2})(I-P_M)\|_{H^{-1/2}_\diamond\to H^{1/2}_\diamond} \leq C\exp\bigl(-c\, M^{1/(d-1)}\bigr)\,\|\sigma_1-\sigma_2\|_{L^{\infty}(\Omega)},
\end{align*}
where $C,c>0$ depend only on $\Omega$, $\Omega_0$ and $\lambda$.
\end{proposition}
\begin{proof}
We fix two open sets $\Omega_1$ and $\Omega_2$, depending only on $\Omega$ and $\Omega_0$, such that $\overline{\Omega_0}\subset\Omega_1\Subset\Omega_2\Subset\Omega$. In the proof, the constants $C,c>0$ depend only on $\Omega$, $\Omega_0$ and $\lambda$.

\smallskip
\noindent\textit{Step 1.} We first prove that, for every $g\in H^{-1/2}_\diamond(\partial\Omega)$,
\begin{equation}
\label{eq:expcompr_step1}
 \|(\Gamma_{\sigma_1}-\Gamma_{\sigma_2})g\|_{H^{1/2}_\diamond} \leq C\,\|\sigma_1-\sigma_2\|_{L^{\infty}(\Omega)}\, \|\nabla\cN_{1}[g]\|_{L^2(\Omega_1)}.
\end{equation}
By \eqref{eq:neumann_weak}, the function $w\coloneqq\cN_{\sigma_1}[g]-\cN_{\sigma_2}[g]$ satisfies
\begin{align*}
 \int_\Omega\sigma_1\nabla w\cdot\nabla v=\int_\Omega(\sigma_2-\sigma_1)\nabla\cN_{\sigma_2}[g]\cdot\nabla v,\qquad v\in H^1(\Omega),
\end{align*}
namely, it is a weak solution to
\begin{align*}
\begin{cases}
 -\nabla\cdot(\sigma_1\nabla{w}) = \nabla\cdot\lc (\sigma_1-\sigma_2)\nabla{\cN_{\sigma_2}[g]} \rc &
 \text{in $\Omega$},\\
 \sigma_1\partial_{\nu}w=0 & \text{on $\partial\Omega$},\\
 \int_{\partial\Omega}w=0.
\end{cases}
\end{align*}
Choosing $v=w$ and using that $\sigma_1-\sigma_2$ vanishes almost everywhere outside $\Omega_1$, we obtain
\begin{align*}
 \|\nabla w\|_{L^2(\Omega)} \leq \lambda^{-1}\,
 \|\sigma_1-\sigma_2\|_{L^{\infty}(\Omega)}\, \|\nabla\cN_{\sigma_2}[g]\|_{L^2(\Omega_1)}.
\end{align*}
Since $\int_{\partial\Omega}w=0$, by the Poincar\'e inequality, we have
\begin{align*}
 \|(\Gamma_{\sigma_1}-\Gamma_{\sigma_2})g\|_{H^{1/2}_\diamond}=\|w|_{\partial\Omega}\|_{H^{1/2}_\diamond}
 \leq C\|w\|_{H^1(\Omega)}\leq C\|\nabla w\|_{L^2(\Omega)}.
\end{align*}
It remains to estimate $\|\nabla\cN_{\sigma_2}[g]\|_{L^2(\Omega_1)}$. Repeating the argument above with the pair $(\sigma_2,1)$ in place of $(\sigma_1,\sigma_2)$, and using that $\|\sigma_2-1\|_{L^\infty(\Omega)}\leq\lambda^{-1}$, we obtain
\begin{align*}
 \|\nabla(\cN_{\sigma_2}[g]-\cN_{1}[g])\|_{L^2(\Omega)} \leq \lambda^{-2}\, \|\nabla\cN_{1}[g]\|_{L^2(\Omega_1)},
\end{align*}
and so $\|\nabla\cN_{\sigma_2}[g]\|_{L^2(\Omega_1)}\leq(1+\lambda^{-2})\|\nabla\cN_{1}[g]\|_{L^2(\Omega_1)}$. Putting everything together, we obtain \eqref{eq:expcompr_step1}.

\smallskip
\noindent\textit{Step 2.} We now prove that, for every $k\geq 1$,
\begin{equation}
\label{eq:expcompr_claim}
 \|(\Gamma_{\sigma_1}-\Gamma_{\sigma_2})\phi_k\|_{H^{1/2}_\diamond} \leq C\,\mu_k^{-1}\exp(-c\,\mu_k)\, \|\sigma_1-\sigma_2\|_{L^{\infty}(\Omega)}.
\end{equation}
By \eqref{eq:neumann_steklov} we have $\cN_1[\phi_k]=\mu_k^{-1}u_k$. Since $u_k$ is harmonic in $\Omega$, by Caccioppoli's inequality and Proposition~\ref{prop:interior_decay_steklov} (applied with $\Omega'=\Omega_2$) we have
\begin{align*}
 \|\nabla u_k\|_{L^2(\Omega_1)} \leq C\|u_k\|_{L^2(\Omega_2)}\leq C\sup_{\Omega_2}|u_k|\leq C\exp(-c\,\mu_k).
\end{align*}
Thus, \eqref{eq:expcompr_claim} follows from \eqref{eq:expcompr_step1} with $g=\phi_k$.

\smallskip
\noindent\textit{Step 3.} We set $T\coloneqq\Gamma_{\sigma_1}-\Gamma_{\sigma_2}$ and we estimate the operator norm of $T(I-P_M)$ with its Hilbert--Schmidt norm, computed with the orthonormal basis $(\mu_k^{1/2} \phi_k)_{k\geq 1}$ of $H^{-1/2}_{\diamond}(\partial\Omega)$. Since $(I-P_M)\phi_k=0$ for $k\leq M$ and $(I-P_M)\phi_k=\phi_k$ for $k>M$, by \eqref{eq:expcompr_claim} and Proposition~\ref{prop:asymptotics_steklov} we have
\begin{align*}
 \|T(I-P_M)\|_{H^{-1/2}_\diamond\to H^{1/2}_\diamond}^2 &\leq
 \sum_{k> M} \|T(\mu_k^{1/2}\phi_k)\|_{H^{1/2}_\diamond}^2
 =\sum_{k> M}\mu_k\, \|T\phi_k\|_{H^{1/2}_\diamond}^2 \\ &\leq
 C\,\|\sigma_1-\sigma_2\|_{L^{\infty}(\Omega)}^2 \sum_{k> M} \mu_k^{-1}\exp(-2c\,\mu_k) \\ &\leq
 C\,\mu_1^{-1}\,\|\sigma_1-\sigma_2\|_{L^{\infty}(\Omega)}^2 \sum_{k> M} \exp\bigl(-2a\, k^{1/(d-1)}\bigr),
\end{align*}
for some $a>0$ depending only on $\Omega$, $\Omega_0$ and $\lambda$. Finally, since $2k^{1/(d-1)}\geq M^{1/(d-1)}+k^{1/(d-1)}$ for $k>M$, we have
\begin{align*}
 \sum_{k> M} \exp\bigl(-2a\, k^{1/(d-1)}\bigr) &\leq
 \exp\bigl(-a\, M^{1/(d-1)}\bigr) \sum_{k\geq 1} \exp\bigl(-a\, k^{1/(d-1)}\bigr) \\ &\leq
 C\exp\bigl(-a\, M^{1/(d-1)}\bigr).
\end{align*}
This concludes the proof.
\end{proof}

We are now in a position to prove our first main result.

\begin{proof}[Proof of Theorem~\ref{thm:steklov}]
Let $\sigma_1,\sigma_2\in\cM$ and $T\coloneqq\Gamma_{\sigma_1}-\Gamma_{\sigma_2}$. In the proof, all the operator norms are from $H^{-1/2}_\diamond(\partial\Omega)$ to $H^{1/2}_\diamond(\partial\Omega)$. We have
\begin{align*}
 T-P_MTP_M=T(I-P_M)+(I-P_M)TP_M.
\end{align*}
Since $T^*=T$, the operator $(I-P_M)TP_M$ is the dual of $P_MT(I-P_M)$. Thus, by Lemma~\ref{lemma:PM},
\begin{align*}
 \|(I-P_M)TP_M\|=\|P_MT(I-P_M)\|\leq\|T(I-P_M)\|,
\end{align*}
and so
\begin{equation}\label{eq:proof_steklov_1}
 \|T\| \leq \|P_MTP_M\|+2\,\|T(I-P_M)\|.
\end{equation}
By Proposition~\ref{prop:exp_compressibility}, which can be applied thanks to \eqref{eq:intro-support}, and by the Lipschitz stability estimate \eqref{eq:intro-full}, we have
\begin{align*}
 2\,\|T(I-P_M)\| &\leq 2C\exp\bigl(-c\, M^{1/(d-1)}\bigr)\,\|\sigma_1-\sigma_2\|_{L^{\infty}(\Omega)} \\ &\leq
 2C\exp\bigl(-c\, M^{1/(d-1)}\bigr)\,C_{\cM}\, \|T\|.
\end{align*}
If $M\geq\bigl(c^{-1}\log(4C\,C_{\cM})\bigr)^{d-1}$, the right-hand side is bounded by $\frac12\|T\|$, and \eqref{eq:ntd_projection} follows from \eqref{eq:proof_steklov_1}. Since $C_{\cM}\geq 2$, we have $\log(4C\,C_{\cM})\leq C'\log C_{\cM}$ for some $C'$ depending only on $C$, and so this condition on $M$ is implied by \eqref{eq:Mestimate}, for a suitable choice of the constant. Finally, \eqref{eq:first_finmeas} follows from \eqref{eq:ntd_projection} and \eqref{eq:intro-full}.
\end{proof}

\begin{remark}[Number of scalar measurements]\label{rem:measurements}
By the symmetry of $\Gamma_\sigma$, the operator $P_M\Gamma_\sigma P_M$ is determined by the $M(M+1)/2$ scalar measurements $\langle\phi_j,\Gamma_\sigma\phi_k\rangle$, $1\leq j\leq k\leq M$. These are obtained from the $M$ boundary currents $\phi_1,\dots,\phi_M$.
\end{remark}

\begin{remark}[A lower bound for the Lipschitz constant]\label{rem:lower_bound}
Theorem~\ref{thm:steklov} also yields a lower bound for the Lipschitz constant in terms of the dimension of the set of unknowns. Let $\cM$ be as in Theorem~\ref{thm:steklov}, and assume in addition that $\cM$ contains a subset which is homeomorphic, with respect to the topology of $L^\infty(\Omega)$, to a nonempty open subset of $\bR^N$. This is the case, for instance, if $\cM$ is an $N$-dimensional manifold, or if $\cM$ is the set of the piecewise constant conductivities on $N$ subdomains of $\Omega_0$ with values in $[\lambda,\lambda^{-1}]$. Then
\begin{equation}\label{eq:lower_bound}
 C_{\cM}\geq \exp\Bigl(c\,N^{\frac{1}{2(d-1)}}\Bigr),
\end{equation}
where $c>0$ depends only on $\Omega$, $\Omega_0$ and $\lambda$. Indeed, let $M$ be the smallest integer satisfying \eqref{eq:Mestimate}. By Theorem~\ref{thm:steklov}, the map
\[
 \cM\ni\sigma\longmapsto \bigl(\langle \phi_j,\Gamma_\sigma\phi_k\rangle\bigr)_{1\leq j\leq k\leq M}\in\bR^{M(M+1)/2}
\]
is injective, and it is continuous by \eqref{eq:ntd_lip}. By the invariance of domain theorem, there are no continuous injective maps from a nonempty open subset of $\bR^N$ into $\bR^D$ with $D<N$. Therefore $N\leq M(M+1)/2\leq M^2$. Since $C_{\cM}\geq 2$, we have $M\leq C(\log C_{\cM})^{d-1}+1\lesssim(\log C_{\cM})^{d-1}$, and \eqref{eq:lower_bound} follows.

For piecewise constant conductivities on $N$ subdomains, the bound \eqref{eq:lower_bound} should be compared with \eqref{eq:intro-rondi}, which was obtained in \cite{Ron06} with an entropy argument, in the case where $\Omega$ is the unit ball and the subdomains are $N$ subcubes of a cube contained in $\Omega$: the exponent $\frac{1}{2(d-1)}$ in \eqref{eq:lower_bound} is slightly larger than $\frac{1}{2d-1}$, and thus it improves the lower bound from \cite{Ron06}. In particular, for every class $\cM$ as above, any sufficient number of measurements which is polynomial in $C_{\cM}$ is exponential in a power of $N$.
\end{remark}

\section{The complete electrode model}
\label{sec:cem}

In this section we introduce the complete electrode model (CEM) and prove Theorem~\ref{thm:cem}.

\subsection{The model and the resistance matrix}
We consider a set of $m\geq 2$ \textit{electrodes} $\{e_1,\dots,e_m\}$, which we identify with closed Lipschitz subdomains of $\partial\Omega$ with positive surface measure and with pairwise disjoint (relative) interiors. We set $e\coloneqq \bigcup_{j=1}^m e_j$ and we denote by $h>0$ the \textit{electrode size}, namely
\begin{align*}
 h\coloneqq\max_{j=1,\dots,m} \diam(e_j).
\end{align*}
We consider \textit{contact impedances} $z_1,\dots,z_m>0$, which are assumed to be known. We endow $\bR^m$ with the inner product and norm
\begin{equation}
\label{eq:weighted_norm}
 \langle J,V\rangle_e\coloneqq\sum_{j=1}^m |e_j|\, J_jV_j,\qquad
 \|J\|_{e}\coloneqq \lc \sum_{j=1}^m |e_j|\, J_j^2 \rc^{1/2},
\end{equation}
and define the subspace
\begin{align*}
 \bR_{\diamond}^m \coloneqq
 \bigl\{J\in\bR^m\colon\ \langle J,\one\rangle_e=0 \bigr\},\qquad \one\coloneqq(1,\dots,1)\in\bR^m.
\end{align*}
Given $\sigma\in L^{\infty}_{\lambda}(\Omega)$ and a current pattern $J\in\bR^m_{\diamond}$, we consider the problem of finding $(w,W)\in H^1(\Omega)\times \bR^m_{\diamond}$ such that
\begin{equation}\label{eq:cem_strong}
\begin{cases}
 -\nabla\cdot(\sigma\nabla{w}) = 0 & \text{in $\Omega$},\\
 \fint_{e_j} \sigma\partial_{\nu}w = J_j & \text{for $j=1,\dots,m$},\\
 \sigma\partial_{\nu}w = 0 & \text{on $\partial\Omega\setminus e$},\\
 w+z_j\,\sigma\partial_{\nu}w = W_j & \text{on $e_j$, for $j=1,\dots,m$}.
\end{cases}
\end{equation}
Here, $J_j$ is the average current density injected through the electrode $e_j$ and $W_j$ is the voltage measured on $e_j$; the condition $W\in\bR^m_\diamond$ fixes the ground level of the potential. The weak formulation of \eqref{eq:cem_strong} is
\begin{equation}
\label{eq:cem_weak}
 \int_{\Omega} \sigma\nabla{w}\cdot\nabla{v} +
\sum_{j=1}^m \frac{1}{z_j}\int_{e_j} (w-W_j)(v-V_j) = \langle J,V\rangle_e,
\end{equation}
which should be satisfied for all $(v,V)\in H^1(\Omega)\times\bR^m$.

We now show the well-posedness of \eqref{eq:cem_weak}, originally shown in \cite{SCI92}. We reproduce the proof here to highlight the precise dependence of the stability constants on the electrode configuration, which will be crucial in what follows.
\begin{proposition}
\label{prop:cem_wellpos}
Assume that $Z\leq z_j\leq Z^{-1}$ for $j=1,\dots,m$, for some $Z\in(0,1]$, and that $|\partial\Omega|\leq\theta|e|$ for some $\theta\geq 1$. For every $\sigma\in L^{\infty}_{\lambda}(\Omega)$ and $J\in\bR^m_{\diamond}$, there exists a unique $(w,W)\in H^1(\Omega)\times\bR^m_{\diamond}$ satisfying \eqref{eq:cem_weak} for all $(v,V)\in H^1(\Omega)\times\bR^m$. Moreover,
\begin{align*}
 \|w\|_{H^1(\Omega)}+\|W\|_{e}+\Bigl( \sum_{j=1}^m \|w-W_j\|_{L^2(e_j)}^2 \Bigr)^{1/2} \leq C\,\|J\|_{e},
\end{align*}
where $C>0$ depends only on $\Omega$, $\lambda$, $Z$ and $\theta$.
\end{proposition}
\begin{proof}
Since $J\in\bR^m_\diamond$, both sides of \eqref{eq:cem_weak} are unchanged if $(v,V)$ is replaced by $(v+t,V+t\one)$ with $t\in\bR$. Therefore, it is enough to find a unique $(w,W)\in X\coloneqq H^1(\Omega)\times\bR^m_{\diamond}$ satisfying \eqref{eq:cem_weak} for all $(v,V)\in X$, and we shall verify the hypotheses of the Lax--Milgram lemma in $X$. We consider on $X$ the norm $\|(v,V)\|_X\coloneqq\|v\|_{H^1(\Omega)}+\|V\|_e$ and the quantity
\begin{equation}
\label{eq:alternative_norm}
 |||(v,V)|||\coloneqq\|\nabla{v}\|_{L^2(\Omega)} + \Bigl( \sum_{j=1}^m \|v-V_j\|_{L^2(e_j)}^2 \Bigr)^{1/2}.
\end{equation}
The right-hand side of \eqref{eq:cem_weak} is a linear functional of $(v,V)$ bounded by $\|J\|_e\|V\|_e$. The left-hand side is a bilinear form $B_\sigma\bigl((w,W),(v,V)\bigr)$ which satisfies
\begin{align*}
 \bigl|B_\sigma\bigl((w,W),(v,V)\bigr)\bigr|&\leq\max\{\lambda^{-1},Z^{-1}\}\,|||(w,W)|||\,|||(v,V)|||,\\
 B_\sigma\bigl((w,W),(w,W)\bigr)&\geq\tfrac12\min\{\lambda,Z\}\,|||(w,W)|||^2.
\end{align*}
Therefore, it is enough to prove that
\begin{equation}\label{eq:norm_equivalence}
 c\,|||(v,V)|||\leq\|(v,V)\|_X\leq C\,|||(v,V)|||,\qquad (v,V)\in X,
\end{equation}
with constants depending only on $\Omega$ and $\theta$. Indeed, the Lax--Milgram lemma then yields the existence and uniqueness of the solution, and the estimate follows from
\[
 |||(w,W)|||^2\lesssim\langle J,W\rangle_e\leq\|J\|_e\,\|W\|_e\lesssim\|J\|_e\,|||(w,W)|||.
\]

The first inequality in \eqref{eq:norm_equivalence} follows from the trace theorem, since
\begin{align*}
 \Bigl( \sum_{j=1}^m \|v-V_j\|_{L^2(e_j)}^2 \Bigr)^{1/2} \leq
 \|v\|_{L^2(e)} + \|V\|_{e} \leq C\|v\|_{H^1(\Omega)} + \|V\|_{e}.
\end{align*}
We now prove the second one. Let $(v,V)\in X$ and set $\bar v\coloneqq\fint_\Omega v$. Since $\langle V,\one\rangle_e=0$, we have
\begin{align*}
 |e|\,\bar v=\sum_{j=1}^m|e_j|\,(\bar v-V_j)=\sum_{j=1}^m\int_{e_j}\bigl((\bar v-v)+(v-V_j)\bigr),
\end{align*}
and so, by Cauchy-Schwarz, the trace theorem and Poincar\'e inequality,
\begin{align*}
 |\bar v| &\leq
 |e|^{-1/2}\, \|v-\bar v\|_{L^2(\partial\Omega)} +
 |e|^{-1/2}\, \Bigl( \sum_{j=1}^m \|v-V_j\|_{L^2(e_j)}^2 \Bigr)^{1/2} \leq
 C\,|e|^{-1/2}\, |||(v,V)|||.
\end{align*}
Since $|e|^{-1}\leq\theta\,|\partial\Omega|^{-1}$, using again Poincar\'e inequality we obtain
\begin{align*}
 \|v\|_{H^1(\Omega)} \leq \|v-\bar v\|_{H^1(\Omega)}+|\Omega|^{1/2}\,|\bar v|\leq C\,|||(v,V)|||.
\end{align*}
Finally, by the trace theorem,
\begin{align*}
 \|V\|_{e} \leq
 \|v\|_{L^2(e)} + \Bigl( \sum_{j=1}^m \|v-V_j\|_{L^2(e_j)}^2 \Bigr)^{1/2} \leq C\,|||(v,V)|||.
\end{align*}
This concludes the proof.
\end{proof}
From now on, we denote the unique solution to \eqref{eq:cem_weak} by $(w_{\sigma}^J,W_{\sigma}^J)$.
\begin{definition}
Let $\sigma\in L^{\infty}_{\lambda}(\Omega)$. The \textit{resistance matrix} $R_{\sigma}\in\bR^{m\times m}$ is the matrix representing the linear operator on $\bR^m$ defined by
\begin{align*}
 R_{\sigma}J = W_{\sigma}^J\quad\text{for }J\in\bR^m_\diamond,\qquad R_{\sigma}\one=0.
\end{align*}
\end{definition}
We endow $\bR^{m\times m}$ with the operator norm with respect to the weighted norm on $\bR^m$ introduced in \eqref{eq:weighted_norm}. The current-to-voltage map $R_\sigma$ encodes all the measurements that can be performed with the electrodes $e_1,\dots,e_m$.

\subsection{Factorization of the difference of resistance matrices}
We first prove an Alessandrini-type identity for resistance matrices. A version of this identity, for a particular choice
of the current patterns, was already used in \cite{HHH11} for the analysis of the point
electrode model.
\begin{proposition}[Alessandrini-type identity]
\label{prop:alessandrini}
Let $\sigma_1,\sigma_2\in L^\infty_\lambda(\Omega)$. The matrices $R_{\sigma_i}$ are symmetric with respect to the inner product \eqref{eq:weighted_norm}, and for every $J_1,J_2\in\bR^m_\diamond$ we have
\begin{align*}
 \int_{\Omega}(\sigma_1-\sigma_2)\,
 \nabla{w_{\sigma_1}^{J_1}}\cdot \nabla{w_{\sigma_2}^{J_2}} =
 \langle J_1,(R_{\sigma_2}-R_{\sigma_1})J_2 \rangle_e.
\end{align*}
\end{proposition}
\begin{proof}
Choosing $(w,W)=(w_{\sigma_1}^{J_1},W_{\sigma_1}^{J_1})$ and $(v,V)=(w_{\sigma_2}^{J_2},W_{\sigma_2}^{J_2})$ in \eqref{eq:cem_weak} we obtain
\begin{align*}
 \int_{\Omega} \sigma_1\nabla{w_{\sigma_1}^{J_1}}\cdot\nabla{w_{\sigma_2}^{J_2}}+
 \sum_{j=1}^m \frac{1}{z_j}
 \int_{e_j} (w_{\sigma_1}^{J_1}-W_{\sigma_1,j}^{J_1})(w_{\sigma_2}^{J_2}-W_{\sigma_2,j}^{J_2}) =
 \langle J_1,R_{\sigma_2}J_2 \rangle_e.
\end{align*}
Exchanging the roles of the two solutions, we obtain the same identity with $\sigma_2$ in place of $\sigma_1$ in the first integral and with $\langle J_2,R_{\sigma_1}J_1\rangle_e$ on the right-hand side. When $\sigma_1=\sigma_2$, this shows that $R_{\sigma_1}$ is symmetric on $\bR^m_\diamond$, and so on $\bR^m$, because $R_{\sigma_1}\one=0$ and $R_{\sigma_1}J\in\bR^m_\diamond$ for every $J$. In general, the claim follows by taking the difference of the two identities.
\end{proof}
We now investigate the relation between the NtD maps $\Gamma_{\sigma}$ and the corresponding resistance matrices $R_{\sigma}$.
\begin{proposition}
\label{prop:ntd_resistance}
Under the assumptions of Proposition~\ref{prop:cem_wellpos}, for $\sigma\in L^\infty_\lambda(\Omega)$ and $J\in\bR^m_\diamond$ let
\begin{align*}
 A_{\sigma}J \coloneqq \sum_{j=1}^m
 \frac{1}{z_j}\,\bigl(W_{\sigma,j}^J-w_{\sigma}^J|_{\partial\Omega}\bigr)\, \one_{e_j}.
\end{align*}
Then
\begin{equation}
\label{eq:ntd_resistance}
 w_{\sigma}^J-\fint_{\partial\Omega}w_{\sigma}^J = \cN_{\sigma}[A_{\sigma}J],\qquad J_j = \fint_{e_j} A_{\sigma}J,\quad j=1,\dots,m.
\end{equation}
Moreover, $A_{\sigma}\colon \bR_{\diamond}^m\rightarrow L^2_{\diamond}(\partial\Omega)$ is a linear operator whose norm is bounded by a constant depending only on $\Omega$, $\lambda$, $Z$ and $\theta$.
\end{proposition}
\begin{proof}
Choosing $V=0$ in \eqref{eq:cem_weak} we see that $w^J_\sigma$ satisfies \eqref{eq:neumann_weak} with $g=A_{\sigma}J$, namely, $A_\sigma J$ is the Neumann datum of $w_{\sigma}^J$. Choosing $v=0$ and $V$ equal to the $j$-th vector of the canonical basis of $\bR^m$ in \eqref{eq:cem_weak}, we obtain the second identity in \eqref{eq:ntd_resistance}, which in turn implies that $\int_{\partial\Omega}A_\sigma J=\langle J,\one\rangle_e=0$, and so the first identity follows. Finally, by Proposition~\ref{prop:cem_wellpos},
\begin{align*}
 \|A_{\sigma}J\|_{L^2(\partial\Omega)}^2 \leq Z^{-2}
 \sum_{j=1}^m \|W_{\sigma,j}^J-w_{\sigma}^J\|_{L^2(e_j)}^2 \leq C\,\|J\|_{e}^2.
\end{align*}
This concludes the proof.
\end{proof}

We are now able to show an explicit formula connecting differences of resistance matrices and of NtD maps. Estimates relating differences of resistance matrices to differences of Neumann-to-Dirichlet maps were obtained in \cite[Proposition~3.5]{Ron15} and \cite[Proposition~3.1]{FR24}. We derive here an exact factorization of the former through the latter, which will play a crucial role in the proof of Theorem~\ref{thm:cem}.

\begin{proposition}
\label{prop:cem_identity}
Under the assumptions of Proposition~\ref{prop:cem_wellpos}, for every $\sigma_1,\sigma_2\in L^\infty_\lambda(\Omega)$ we have
\begin{align*}
 R_{\sigma_1}-R_{\sigma_2} = A_{\sigma_1}^*(\Gamma_{\sigma_1}-\Gamma_{\sigma_2})A_{\sigma_2}\quad\text{on }\bR^m_\diamond,
\end{align*}
where $A_{\sigma_1}^*\colon L^2_\diamond(\partial\Omega)\to\bR^m_\diamond$ is the adjoint of $A_{\sigma_1}$ with respect to the inner products of $L^2(\partial\Omega)$ and \eqref{eq:weighted_norm}.
\end{proposition}
\begin{proof}
Let $J_1,J_2\in\bR^m_\diamond$. Using Proposition~\ref{prop:alessandrini}, Proposition~\ref{prop:ntd_resistance} and Alessandrini's identity for NtD maps \eqref{eq:alessandrini_ntd}, we have
\begin{align*}
 \langle J_1,(R_{\sigma_2}-R_{\sigma_1})J_2 \rangle_e &=
 \int_{\Omega}(\sigma_1-\sigma_2)\,\nabla{w_{\sigma_1}^{J_1}}\cdot
 \nabla{w_{\sigma_2}^{J_2}} \\ &=
 \int_{\Omega}(\sigma_1-\sigma_2)\,\nabla{\cN_{\sigma_1}[A_{\sigma_1}J_1]}\cdot
 \nabla{\cN_{\sigma_2}[A_{\sigma_2}J_2]} \\ &=
 \langle A_{\sigma_1}J_1,(\Gamma_{\sigma_2}-\Gamma_{\sigma_1})A_{\sigma_2}J_2 \rangle.
\end{align*}
Since $(R_{\sigma_2}-R_{\sigma_1})J_2\in\bR^m_\diamond$, this implies the claim.
\end{proof}

\subsection{Approximation of boundary currents with electrodes}
We now consider the discretization of NtD maps via the CEM, as introduced in \cite{Hyv04,LHH08,Hyv09}, with some suitable modifications already considered in \cite{FR24}. We make the following assumptions on the electrode configuration.

\begin{assumption}[Electrode configuration]\label{ass:electrodes}
There exist $Z\in(0,1]$, $\theta\geq 1$ and $\eta>0$ such that the following holds.
\begin{enumerate}[label=\textup{(\alph*)}]
 \item The contact impedances satisfy
 \begin{align*}
  Z\leq z_j\leq Z^{-1},\qquad j=1,\dots,m.
 \end{align*}
 \item There exists a set of \textit{extended electrodes} $\{\tilde{e}_1,\dots,\tilde{e}_m\}$, which are closed Lipschitz subdomains of $\partial\Omega$ with pairwise disjoint (relative) interiors, such that $e_j\subset\tilde{e}_j$ for $j=1,\dots,m$, $\partial\Omega=\bigcup_{j=1}^m \tilde{e}_j$ and
 \begin{align*}
  \max_{j=1,\dots,m} \frac{|\tilde{e}_j|}{|e_j|}\leq \theta,\qquad
  \max_{j=1,\dots,m} \frac{\diam(\tilde{e}_j)}{|\tilde{e}_j|^{1/(d-1)}}\leq \eta.
 \end{align*}
\end{enumerate}
\end{assumption}
Note that the first bound in (b) implies that $|\partial\Omega|\leq \theta|e|$, so that Propositions~\ref{prop:cem_wellpos}, \ref{prop:ntd_resistance} and~\ref{prop:cem_identity} can be applied. Note also that the boundaries of the electrodes and of the extended electrodes have zero surface measure. We now introduce the following operators.
\begin{enumerate}
 \item The operator $\Psi\colon L^2_{\diamond}(\partial\Omega)\rightarrow \bR^m_{\diamond}$ defined by
 \begin{align*}
  (\Psi f)_j \coloneqq \fint_{e_j}f - \fint_e f,\qquad j=1,\dots,m.
 \end{align*}
 In other words, $\Psi f$ is the orthogonal projection onto $\bR^m_\diamond$, with respect to the inner product \eqref{eq:weighted_norm}, of the vector $\bigl(\fint_{e_j}f\bigr)_{j=1}^m$.
 \item The operator $E\colon \bR^m_{\diamond}\rightarrow L^2_{\diamond}(\partial\Omega)$ defined by
 \begin{align*}
  EV \coloneqq \Pi_\diamond\Bigl[ \sum_{j=1}^m V_j\,\one_{\tilde{e}_j}\Bigr],
 \end{align*}
 where $\Pi_\diamond f\coloneqq f-\fint_{\partial\Omega}f$ is the orthogonal projection of $L^2(\partial\Omega)$ onto $L^2_{\diamond}(\partial\Omega)$.
 \item The operator $Q\colon L^2_{\diamond}(\partial\Omega)\rightarrow L^2_{\diamond}(\partial\Omega)$ defined by
 \begin{align*}
  Qf \coloneqq \sum_{j=1}^m \frac{1}{|e_j|} \lc \int_{\tilde{e}_j} f\rc \one_{e_j}.
 \end{align*}
\end{enumerate}
In the next result, $\|\cdot\|$ denotes the operator norm with respect to the norms of $L^2_\diamond(\partial\Omega)$ and $\|\cdot\|_e$, unless otherwise specified.
\begin{proposition}
\label{prop:cem_properties}
Let Assumption~\ref{ass:electrodes} hold and let $\sigma\in L^\infty_\lambda(\Omega)$. The following properties hold true.
\begin{enumerate}[label=\textup{(\roman*)}]
 \item We have $\|\Psi\|\leq 1$, $\|E\|\leq\theta^{1/2}$ and $\|Q\|\leq\theta^{1/2}$.
 \item We have $(E\Psi)^* = Q$.
 \item There exists $C_1>0$, depending only on $\Omega$, $\theta$ and $\eta$, such that
 \begin{align*}
  \|I-E\Psi\|_{H^{1/2}_\diamond\to L^2_\diamond} \leq C_1\, h^{1/2}.
 \end{align*}
 \item We have
 \begin{align*}
  \|I-Q\|_{L^2_\diamond\to H^{-1/2}_\diamond} \leq C_1\, h^{1/2}.
 \end{align*}
 \item We have $QA_{\sigma}\Psi Q = Q$.
 \item There exists $C_2>0$, depending only on $\Omega$, $\lambda$, $Z$, $\theta$ and $\eta$, such that
 \begin{align*}
  \|I-A_{\sigma}\Psi Q\|_{L^2_\diamond\to H^{-1/2}_\diamond} \leq C_2\, h^{1/2}.
 \end{align*}
\end{enumerate}
\end{proposition}
\begin{proof}
We first consider the bounds in (i) for $\Psi$ and $E$. For $\Psi$, since orthogonal projections are non-expansive, by Cauchy--Schwarz we get
\begin{align*}
 \|\Psi f\|^2_{e} \leq \sum_{j=1}^m |e_j|\, \Bigl| \fint_{e_j}f \Bigr|^2 \leq
 \sum_{j=1}^m \int_{e_j} |f|^2 \leq \|f\|_{L^2(\partial\Omega)}^2.
\end{align*}
For $E$, we have
\begin{align*}
 \|EV\|_{L^2(\partial\Omega)}^2 &\leq
 \Bigl\| \sum_{j=1}^m V_j\,\one_{\tilde{e}_j} \Bigr\|_{L^2(\partial\Omega)}^2 =
 \sum_{j=1}^m |\tilde{e}_j|\, V_j^2 \leq
 \theta\sum_{j=1}^m |e_j|\, V_j^2 = \theta\,\|V\|_{e}^2.
\end{align*}
The bound for $Q$ follows from these two bounds once we have shown (ii), which we now prove. Let $f,g\in L^2_\diamond(\partial\Omega)$. Since $\Pi_\diamond 1=0$ and $g$ has zero mean, we have
\begin{align*}
 \langle E\Psi f,g \rangle &=
 \int_{\partial\Omega} \sum_{j=1}^m \Bigl( \fint_{e_j} f(x)\,\diff{x} \Bigr)\one_{\tilde{e}_j}(y)\, g(y)\,\diff{y} \\ &=
 \int_{\partial\Omega} f(x) \sum_{j=1}^m \frac{1}{|e_j|}\Bigl( \int_{\tilde{e}_j}g(y)\,\diff{y} \Bigr) \one_{e_j}(x)\,\diff{x} = \langle f,Qg \rangle.
\end{align*}

We now prove (iii). For $f\in H^{1/2}_\diamond(\partial\Omega)$ we have $(I-E\Psi)f=\Pi_\diamond\bigl[f-\sum_j\bigl(\fint_{e_j}f\bigr)\one_{\tilde e_j}\bigr]$, and so
\begin{align*}
 \|(I-E\Psi)f\|_{L^2(\partial\Omega)}^2 &\leq
 \sum_{j=1}^m \int_{\tilde{e}_j} \Bigl| f(x)-\fint_{e_j} f(y)\,\diff{y} \Bigr|^2\,\diff{x} \\ &=
 \sum_{j=1}^m \int_{\tilde{e}_j} \Bigl| \fint_{e_j}\bigl( f(x)-f(y)\bigr)\,\diff{y} \Bigr|^2\,\diff{x} \\ &\leq
 \sum_{j=1}^m \frac{1}{|e_j|} \int_{\tilde{e}_j\times e_j} |f(x)-f(y)|^2\,\diff{x}\,\diff{y} \\ &\leq
 \sum_{j=1}^m \frac{\diam(\tilde{e}_j)^d}{|e_j|}
 \int_{\tilde{e}_j\times \tilde{e}_j} \frac{|f(x)-f(y)|^2}{|x-y|^d}\,\diff{x}\,\diff{y} \\ &\leq
 \max_{j=1,\dots,m} \lc \frac{\diam(\tilde{e}_j)^d}{|e_j|} \rc [f]_{H^{1/2}(\partial\Omega)}^2,
\end{align*}
where
\[
 [f]_{H^{1/2}(\partial\Omega)}^2\coloneqq\int_{\partial\Omega\times\partial\Omega}\frac{|f(x)-f(y)|^2}{|x-y|^d}\,\diff{x}\,\diff{y}
\]
is the Gagliardo seminorm, which satisfies $[f]_{H^{1/2}(\partial\Omega)}\leq C\|f\|_{H^{1/2}(\partial\Omega)}\leq C\|f\|_{H^{1/2}_\diamond}$ by Lemma~\ref{lemma:equivalent_norms}. Since $\partial\Omega$ is a compact smooth hypersurface, we have 
\begin{equation}\label{eq:diam-leb}
|S|\leq C\diam(S)^{d-1}
\end{equation}
for every measurable $S\subset\partial\Omega$, with $C$ depending only on $\Omega$. Thus, the constant in the estimate can be bounded by
\begin{align*}
 \max_{j=1,\dots,m} \lc \frac{\diam(\tilde{e}_j)^d}{|e_j|} \rc &\leq
 \eta^d \max_{j=1,\dots,m} \lc \frac{|\tilde{e}_j|}{|e_j|}\, |\tilde{e}_j|^{1/(d-1)} \rc \\ &\leq
 \eta^d\, \theta^{1+1/(d-1)} \max_{j=1,\dots,m} |e_j|^{1/(d-1)} \\ &\leq
 C\,\eta^d\, \theta^{1+1/(d-1)}\, h.
\end{align*}

Property (iv) follows from (ii) and (iii), by Lemma~\ref{lemma:PM}.

We now prove (v). Let $f\in L^2_\diamond(\partial\Omega)$. Since $\fint_e Qf=|e|^{-1}\int_{\partial\Omega}f=0$, the vector $J\coloneqq \Psi Q f\in\bR^m_\diamond$ is given by
\begin{align*}
 J_j = \frac{1}{|e_j|} \int_{\tilde{e}_j}f,\qquad j=1,\dots,m.
\end{align*}
By the second identity in \eqref{eq:ntd_resistance}, and since $A_\sigma J$ vanishes outside $e$, we have
\begin{align*}
 J_j = \frac{1}{|e_j|} \int_{e_j} A_{\sigma}J =
 \frac{1}{|e_j|} \int_{\tilde{e}_j}A_{\sigma}J.
\end{align*}
Thus,
\begin{align*}
 QA_{\sigma}\Psi Qf &=
 \sum_{j=1}^m \frac{1}{|e_j|} \lc \int_{\tilde{e}_j} A_{\sigma}J\rc \one_{e_j} =
 \sum_{j=1}^m J_j\, \one_{e_j} =
 \sum_{j=1}^m \frac{1}{|e_j|} \lc \int_{\tilde{e}_j}f \rc\one_{e_j} = Qf,
\end{align*}
which concludes the proof of (v).

Finally, we prove (vi). Using (v), we can write
\begin{align*}
 I-A_{\sigma}\Psi Q &= I-QA_{\sigma}\Psi Q + QA_{\sigma}\Psi Q -A_{\sigma}\Psi Q =
 (I-Q) - (I-Q) A_{\sigma}\Psi Q.
\end{align*}
The claim follows from (iv), (i) and the bound on the norm of $A_\sigma$ given in Proposition~\ref{prop:ntd_resistance}.
\end{proof}

\subsection{Stability with finitely many electrodes}
We can now prove our second main result.

\begin{proof}[Proof of Theorem~\ref{thm:cem}]
Let $C_0$ denote the constant $C$ of Theorem~\ref{thm:steklov}, and let $M$ be the smallest integer such that $M\geq C_0(\log C_{\cM})^{d-1}$. Since $C_{\cM}\geq 2$, we have $M\lesssim(\log C_{\cM})^{d-1}$, and so, by Proposition~\ref{prop:asymptotics_steklov},
\begin{equation}\label{eq:muM_bound}
 \mu_M\leq C_3\log C_{\cM},
\end{equation}
where $C_3>0$ depends only on $\Omega$, $\Omega_0$ and $\lambda$. Let $\sigma_1,\sigma_2\in\cM$ and $T\coloneqq\Gamma_{\sigma_1}-\Gamma_{\sigma_2}$. By Theorem~\ref{thm:steklov} we have
\begin{equation}\label{eq:proof_cem_1}
 \|T\|_{H^{-1/2}_\diamond\to H^{1/2}_\diamond} \leq 2\,
 \|P_M TP_M\|_{H^{-1/2}_\diamond\to H^{1/2}_\diamond}.
\end{equation}
We set $F_i\coloneqq A_{\sigma_i}\Psi Q\colon L^2_\diamond(\partial\Omega)\to L^2_\diamond(\partial\Omega)$ for $i=1,2$. We have
\begin{equation}\label{eq:proof_cem_2}
 P_MTP_M=P_M F_1^*T F_2 P_M+P_M (I-F_1^*)T P_M+P_M F_1^*T (I-F_2) P_M.
\end{equation}
We estimate the three terms separately. Thanks to Proposition~\ref{prop:cem_identity}, Proposition~\ref{prop:cem_properties} and Lemma~\ref{lemma:PM}, the first term can be estimated by
\begin{align*}
 \|P_M F_1^*T F_2 P_M\|_{H^{-1/2}_\diamond\to H^{1/2}_\diamond} &=
 \|P_M Q^* \Psi^* A_{\sigma_1}^*T A_{\sigma_2}\Psi Q P_M\|_{H^{-1/2}_\diamond\to H^{1/2}_\diamond} \\ &=
 \|P_M Q^* \Psi^* (R_{\sigma_1}-R_{\sigma_2})\Psi Q P_M\|_{H^{-1/2}_\diamond\to H^{1/2}_\diamond} \\ &\leq
 \theta\, \|P_M\|_{L^2_\diamond\to H^{1/2}_\diamond}\, \|P_M\|_{H^{-1/2}_\diamond\to L^2_\diamond}\, \|R_{\sigma_1}-R_{\sigma_2}\| \\ &\leq
 \theta\,\mu_M\, \|R_{\sigma_1}-R_{\sigma_2}\|.
\end{align*}
For the other two terms, by (vi) in Proposition~\ref{prop:cem_properties} and Lemma~\ref{lemma:PM} we have
\begin{align*}
 \|(I-F_i) P_M\|_{H^{-1/2}_\diamond\to H^{-1/2}_\diamond} \leq
 \|I-F_i\|_{L^2_\diamond\to H^{-1/2}_\diamond}\,
 \|P_M\|_{H^{-1/2}_\diamond\to L^2_\diamond} \leq C_2\,(h\,\mu_M)^{1/2}\eqqcolon\varepsilon_h,
\end{align*}
and therefore
\begin{align*}
 \|F_i P_M\|_{H^{-1/2}_\diamond\to H^{-1/2}_\diamond} \leq
 \|P_M\|_{H^{-1/2}_\diamond\to H^{-1/2}_\diamond} +
 \|(I-F_i) P_M\|_{H^{-1/2}_\diamond\to H^{-1/2}_\diamond} \leq 1+\varepsilon_h.
\end{align*}
Since $P_M(I-F_1^*)$ and $P_MF_1^*$, as operators in $H^{1/2}_\diamond(\partial\Omega)$, are the dual operators of $(I-F_1)P_M$ and $F_1P_M$, respectively, by Lemma~\ref{lemma:PM} they satisfy the same bounds. Thus
\begin{align*}
 \|P_M (I-F_1^*)T P_M\|_{H^{-1/2}_\diamond\to H^{1/2}_\diamond}&\leq\varepsilon_h\,\|T\|_{H^{-1/2}_\diamond\to H^{1/2}_\diamond},\\
 \|P_M F_1^*T (I-F_2) P_M\|_{H^{-1/2}_\diamond\to H^{1/2}_\diamond}&\leq(1+\varepsilon_h)\,\varepsilon_h\,\|T\|_{H^{-1/2}_\diamond\to H^{1/2}_\diamond}.
\end{align*}
Inserting these estimates into \eqref{eq:proof_cem_2} and \eqref{eq:proof_cem_1}, we obtain
\begin{align*}
 \|T\|_{H^{-1/2}_\diamond\to H^{1/2}_\diamond} \leq
 2\,\theta\,\mu_M\, \|R_{\sigma_1}-R_{\sigma_2}\| + 2\,\varepsilon_h(2+\varepsilon_h)\, \|T\|_{H^{-1/2}_\diamond\to H^{1/2}_\diamond}.
\end{align*}
If $\varepsilon_h\leq\frac1{10}$, then $2\,\varepsilon_h(2+\varepsilon_h)\leq\frac12$, and the second term on the right-hand side can be absorbed by the left-hand side. By \eqref{eq:muM_bound}, the condition $\varepsilon_h\leq\frac{1}{10}$ is satisfied if $h\leq c\,(\log C_{\cM})^{-1}$ with $c\coloneqq(100\, C_2^2\, C_3)^{-1}$, and in this case we obtain
\begin{equation}
\label{eq:ntd_resistance_bound}
 \|\Gamma_{\sigma_1}-\Gamma_{\sigma_2}\|_{H^{-1/2}_\diamond\to H^{1/2}_\diamond} \leq 4\,\theta\,\mu_M\, \|R_{\sigma_1}-R_{\sigma_2}\|\leq 4\,\theta\, C_3\log(C_{\cM})\, \|R_{\sigma_1}-R_{\sigma_2}\|.
\end{equation}
The estimate \eqref{eq:second_finmeas} follows from \eqref{eq:ntd_resistance_bound} and \eqref{eq:intro-full}.
\end{proof}

\begin{remark}[Number of electrodes]\label{rem:electrodes}
Under Assumption~\ref{ass:electrodes}, by \eqref{eq:diam-leb} we have
\[
 |\partial\Omega|=\sum_{j=1}^m|\tilde e_j|\leq\theta\sum_{j=1}^m|e_j|\leq C\,\theta\, m\, h^{d-1},
\]
where $C$ depends only on $\Omega$, and so $m\gtrsim h^{-(d-1)}$. Conversely, if the electrode configuration is quasi-uniform, in the sense that $|e_j|\geq c_0\,h^{d-1}$ for every $j$ and for some $c_0>0$, then $m\leq|\partial\Omega|/(c_0\,h^{d-1})$, since $|\partial\Omega|\ge\sum_{j=1}^m| e_j|$. Therefore, for quasi-uniform configurations with $h\asymp(\log C_{\cM})^{-1}$, Theorem~\ref{thm:cem} applies with $m\asymp(\log C_{\cM})^{d-1}$ electrodes. The resistance matrix is symmetric and maps $\bR^m_\diamond$ into itself, and so it is determined by $m(m-1)/2$ scalar measurements.
\end{remark}

\section{Quantitative Lipschitz stability for smooth conductivities}\label{sec:smooth}
We now establish an explicit upper bound for the full-data Lipschitz constant in \eqref{eq:intro-full} for classes of smooth conductivities. Throughout the section, with the exception of Subsection~\ref{sub:consequences}, we assume that $d\geq 3$ and $\Omega\subset\bR^d$ is a bounded Lipschitz domain; the definitions of $L^\infty_\lambda(\Omega)$ and of the DtN map $\Lambda_\sigma$ given in Sections~\ref{sec:intro} and~\ref{sec:prelim} extend to this setting. Functions are allowed to be complex-valued, the duality pairing $\langle\cdot,\cdot\rangle$ between $H^{-1/2}(\partial\Omega)$ and $H^{1/2}(\partial\Omega)$ is bilinear. We equip \(H^{1/2}(\partial\Omega)\) with the trace norm \(\|f\|_{H^{1/2}(\partial\Omega)}:=\inf\{\|u\|_{H^1(\Omega)}:u|_{\partial\Omega}=f\}\) and \(H^{-1/2}(\partial\Omega)\) with the corresponding dual norm.

\subsection{Quantitative estimates for CGOs}
\label{sec:quantitative_CGO}
Given a potential $q\in L^\infty(\Omega)$ such that $0$ is not a Dirichlet eigenvalue of $-\Delta+q$ in $\Omega$, we denote by $\Lambda_q\colon H^{1/2}(\partial\Omega)\to H^{-1/2}(\partial\Omega)$ the Dirichlet-to-Neumann map associated with $-\Delta+q$, namely
\[
 \langle\Lambda_qf,\varphi\rangle\coloneqq\int_\Omega\bigl(\nabla u\cdot\nabla v+q\,u\,v\bigr),
\]
where $u\in H^1(\Omega)$ is the solution to $(-\Delta+q)u=0$ in $\Omega$ with $u|_{\partial\Omega}=f$, and $v\in H^1(\Omega)$ is any function with $v|_{\partial\Omega}=\varphi$. We extend such potentials by zero outside $\Omega$. We use the Fourier transform convention $\cF g(\xi)\coloneqq\int_{\bR^d}e^{-ix\cdot\xi}g(x)\,\diff{x}$. We first recall the following classical result from \cite{SU87,nachman1988n}.
\begin{theorem}[Existence of CGOs]
\label{thm:existence_cgos}
Let $B\subset\mathbb R^d$ be an open ball such that $\Omega\Subset B$. There exists a constant $C\geq 1$, depending only on $\Omega,B$, such that the following holds: for every $q\in L^{\infty}(\Omega)$ and for every $\zeta\in\bC^d$ with $\zeta\cdot\zeta=0$ such that
\begin{align*}
    |\zeta| \geq C\max(1,\|q\|_{L^{\infty}(\Omega)}),
\end{align*}
there exists a weak solution $u_{\zeta}\in H^2_{\rm{loc}}(\bR^d)$ of $(-\Delta+q)u=0$ in $\bR^d$ of the form
\begin{align*}
    u_{\zeta}(x) = e^{i\zeta\cdot x}(1+r_{\zeta})
\end{align*}
with $r_{\zeta}\in H^2_{\rm{loc}}(\bR^d)$ satisfying
\begin{equation}
\label{eq:remainder_L2}
    |\zeta| \|r_{\zeta}\|_{L^2(B)} + \|\nabla{r_{\zeta}}\|_{L^2(B)} \leq C(1+\|q\|_{L^{\infty}(\Omega)}).
\end{equation}
\end{theorem}
We are now ready to derive the following estimate.

\begin{lemma}[Quantitative Fourier estimate]
\label{lem:quantitative_fourier_estimate}
Let $q_1,q_2\in L^\infty(\Omega)$ be real-valued potentials such that $0$ is not a Dirichlet eigenvalue of $-\Delta+q_j$ in $\Omega$, $j=1,2$, and set
\begin{align*}
 \kappa\coloneqq\max\bigl\{ 1,\|q_1\|_{L^\infty(\Omega)},\|q_2\|_{L^\infty(\Omega)}\bigr\}.
\end{align*}
There exist constants $C,C_0\geq 1$, depending only on $\Omega$ and $d$, such that, for every $\tau\geq C_0\, \kappa$ and every $\xi\in\bR^d$ with $|\xi|\leq\tau$, we have
\begin{equation}
\label{eq:quantitative_fourier_estimate}
 |\cF(q_1-q_2)(\xi)|
 \leq C e^{C\tau}\,\|\Lambda_{q_1}-\Lambda_{q_2}\|_{H^{1/2}\to H^{-1/2}}
 +\frac{C\kappa}{\tau}\,\|q_1-q_2\|_{L^\infty(\Omega)}.
\end{equation}
\end{lemma}

\begin{proof}
Throughout this proof, $C$ denotes a positive constant depending only on $\Omega$ and $d$. Let $\tau\geq C_0\,\kappa$ and $\xi\in\bR^d$ with $|\xi|\leq\tau$. Since $d\geq 3$, we can choose $k_1,k_2\in\bR^d$ orthogonal to $\xi$ and to each other, with
\begin{align*}
 |k_2|=\tau,\qquad
 |k_1|^2=\tau^2-\frac{|\xi|^2}{4},
\end{align*}
and we set
\begin{equation}
\label{eq:zetaj}
 \zeta_1\coloneqq-\frac{\xi}{2}+k_1+ik_2,
 \qquad
 \zeta_2\coloneqq-\frac{\xi}{2}-k_1-ik_2.
\end{equation}
Then
\begin{align*}
 \zeta_j\cdot\zeta_j=0,\qquad
 \zeta_1+\zeta_2=-\xi,\qquad
 |\zeta_1|=|\zeta_2|=\sqrt{2}\,\tau\geq C_0\,\kappa.
\end{align*}
We choose two fixed balls $B_1,B_2$ with $\overline\Omega\subset B_1\Subset B_2$.
Let $u_j\coloneqq u_{\zeta_j}$ ($j=1,2$) be the solutions from Theorem~\ref{thm:existence_cgos}, with $B=B_2$. Since $\sup_{x\in B_2}|e^{i\zeta_j\cdot x}|\leq e^{C\tau}$ and $\kappa\leq\tau$, by \eqref{eq:remainder_L2} we have
\begin{align*}
 \|u_j\|_{L^2(B_2)}
 &\leq Ce^{C\tau}\lc1+\frac \kappa\tau\rc
 \leq Ce^{C\tau}.
\end{align*}
Moreover, using an interior Caccioppoli estimate for $-\Delta+q_j$ on $B_1\Subset B_2$,
\begin{align*}
 \|u_j|_{\partial\Omega}\|_{H^{1/2}(\partial\Omega)}\leq C\|u_j\|_{H^1(B_1)}
 \leq C(1+\sqrt \kappa)\,\|u_j\|_{L^2(B_2)}
 \leq Ce^{C\tau},
\end{align*}
where the factor $1+\sqrt\kappa$ is absorbed into $e^{C\tau}$, using $\kappa\leq\tau$. By Alessandrini's identity we have
\begin{align*}
 \int_\Omega(q_1-q_2)\,u_1u_2\,\diff{x}
 &=\left\langle(\Lambda_{q_1}-\Lambda_{q_2})
 u_1|_{\partial\Omega},u_2|_{\partial\Omega}\right\rangle.
\end{align*}
Since $u_1u_2=e^{-i\xi\cdot x}
(1+r_1)(1+r_2)$, where $r_j\coloneqq r_{\zeta_j}$, we obtain
\begin{align*}
 |\cF(q_1-q_2)(\xi)|
 &\leq Ce^{C\tau}\,\|\Lambda_{q_1}-\Lambda_{q_2}\|_{H^{1/2}\to H^{-1/2}}\\
 &\quad+\sum_{j=1}^2
 \int_\Omega|q_1-q_2|\,|r_j|\,\diff{x}
 +
 \int_\Omega|q_1-q_2|\,|r_1|\,|r_2|\,\diff{x}.
\end{align*}
Using \eqref{eq:remainder_L2} and the Cauchy--Schwarz inequality,
\begin{align*}
 \int_\Omega|q_1-q_2|\,|r_j|\,\diff{x}
 &\leq\frac{C\kappa}{\tau}\,\|q_1-q_2\|_{L^2(\Omega)}\leq\frac{C\kappa}{\tau}\,\|q_1-q_2\|_{L^\infty(\Omega)},\\
 \int_\Omega|q_1-q_2|\,|r_1|\,|r_2|\,\diff{x}
 &\leq\frac{C\kappa^2}{\tau^2}\,\|q_1-q_2\|_{L^\infty(\Omega)}.
\end{align*}
Since $\kappa/\tau\leq 1$, this gives \eqref{eq:quantitative_fourier_estimate}.
\end{proof}

\subsection{Lipschitz stability}
\label{sec:relative_Lipschitz}
We consider two conductivities $\sigma_1,\sigma_2\in
L^\infty_\lambda(\Omega)\cap W^{2,\infty}(\Omega)$ such that
$\sigma_j=1$ in a neighbourhood of $\partial\Omega$, and we assume that, for some $K\geq1$,
\begin{equation}
\label{eq:K_definition}
 \|\sigma_j\|_{W^{2,\infty}(\Omega)}
 \leq K\,\|\sigma_j\|_{L^\infty(\Omega)},\quad
 \|\sigma_1-\sigma_2\|_{W^{2,\infty}(\Omega)}
 \leq K\,\|\sigma_1-\sigma_2\|_{L^\infty(\Omega)}.
\end{equation}
The second condition in \eqref{eq:K_definition} is an inverse inequality for the difference $\sigma_1-\sigma_2$, with $K$ playing the role of a resolution parameter.

\begin{theorem}[Lipschitz stability for smooth conductivities]
\label{thm:smooth}
Let $\Omega\subset\bR^d$ be a bounded Lipschitz domain,
$d\geq3$, let $\lambda\in(0,1)$ and $K\geq1$. Suppose that
$\sigma_1,\sigma_2\in L^\infty_\lambda(\Omega)\cap
W^{2,\infty}(\Omega)$ satisfy
$\sigma_j=1$ in a neighbourhood of $\partial\Omega$
and \eqref{eq:K_definition}. Then there exists a constant $C>0$,
depending only on $\Omega$, $d$ and $\lambda$, such that
\begin{equation}
\label{eq:relative_Lipschitz}
 \|\sigma_1-\sigma_2\|_{L^\infty(\Omega)}
 \leq \exp\lc CK^\beta\rc
 \|\Lambda_{\sigma_1}-\Lambda_{\sigma_2}\|_{H^{1/2}\to H^{-1/2}},
 \qquad \beta=\frac{d^2+4d+8}{8}.
\end{equation}
\end{theorem}

\begin{proof}
Set
\begin{align*}
 f\coloneqq\sigma_1-\sigma_2,\qquad
 \rho\coloneqq\|f\|_{L^\infty(\Omega)},\qquad
 \varepsilon\coloneqq
 \|\Lambda_{\sigma_1}-\Lambda_{\sigma_2}\|_{H^{1/2}\to H^{-1/2}},
\end{align*}
and we assume without loss of generality that $\rho>0$. In the proof, $C$ and $c$ denote positive constants depending only on $\Omega$, $d$ and $\lambda$. We extend $\sigma_j$
by $1$ to $\bR^d$. The functions $\sigma_j-1$ and $f$ are compactly
supported in $\Omega$ and belong to $W^{2,\infty}(\bR^d)$.

\smallskip
\noindent\textit{Step 1: bounds on the potentials.} By \eqref{eq:K_definition} we have $\|D^2\sigma_j\|_{L^\infty}\leq CK$ and $\|D^2f\|_{L^\infty}\leq CK\rho$. Applying the interpolation inequality
\[
 \|\nabla g\|_{L^\infty(\bR^d)}^2\leq C\,\|g\|_{L^\infty(\bR^d)}\,\|D^2g\|_{L^\infty(\bR^d)},\qquad g\in W^{2,\infty}(\bR^d),
\]
to $g=\sigma_j-1$ and to $g=f$, we obtain
\begin{align}\label{eq:interpolation}
 \|\nabla\sigma_j\|_{L^\infty}\leq C K^{1/2},\qquad
 \|\nabla f\|_{L^\infty}
 \leq C K^{1/2}\rho.
\end{align}
We introduce the potentials
\begin{align*}
 q_j\coloneqq\frac{\Delta\sqrt{\sigma_j}}{\sqrt{\sigma_j}}=\frac{\Delta\sigma_j}{2\sigma_j}
 -\frac{|\nabla\sigma_j|^2}{4\sigma_j^2},
\end{align*}
which are compactly supported in $\Omega$. Since $\sigma_j=1$ near $\partial\Omega$, the Liouville transformation $u\mapsto\sqrt{\sigma_j}\,u$ shows that $0$ is not a Dirichlet eigenvalue of $-\Delta+q_j$ in $\Omega$ and that
\begin{align*}
 \Lambda_{q_j}=\Lambda_{\sigma_j}.
\end{align*}
By \eqref{eq:K_definition}, \eqref{eq:interpolation} and the uniform ellipticity, we have
\begin{align}\label{eq:potential_bounds_0}
 \|q_j\|_{L^\infty}\leq CK.
\end{align}
Moreover, setting $p\coloneqq q_1-q_2$, we have
\begin{align*}
 p&=\frac{\Delta f}{2\sigma_1}
 +\frac{\Delta\sigma_2}{2}
 \lc\frac1{\sigma_1}-\frac1{\sigma_2}\rc
 -\frac{(\nabla\sigma_1+\nabla\sigma_2)\cdot\nabla f}{4\sigma_1^2}
 -\frac{|\nabla\sigma_2|^2}{4}
 \lc\frac1{\sigma_1^2}-\frac1{\sigma_2^2}\rc.
\end{align*}
Since $t\mapsto t^{-1}$ and $t\mapsto t^{-2}$ are Lipschitz on $[\lambda,\lambda^{-1}]$, estimates \eqref{eq:K_definition} and \eqref{eq:interpolation} imply
\begin{equation}
\label{eq:potential_bounds}
    \|p\|_{L^2(\bR^d)} \leq
    C\|p\|_{L^\infty(\bR^d)} \leq CK\rho.
\end{equation}

\smallskip
\noindent\textit{Step 2: from potentials to conductivities.} We now relate the difference of the conductivities to the $H^{-1}$ norm of $p=q_1-q_2$. Let
\begin{align*}
 v\coloneqq\log\sigma_1-\log\sigma_2,
 \qquad a\coloneqq (\sigma_1\sigma_2)^{1/2}.
\end{align*}
Since the conductivities are equal to $1$ near $\partial\Omega$,
we have $v\in H^1_0(\Omega)$. A direct computation gives
\begin{equation}
\label{eq:dirichlet_bvp_conductivities}
\begin{cases}
 -\nabla\cdot\lc a\nabla v\rc=2a(q_2-q_1)&\text{in }\Omega,\\
 v=0&\text{on }\partial\Omega.
\end{cases}
\end{equation}
By the uniform ellipticity and \eqref{eq:interpolation},
\begin{align*}
    \lambda\leq a\leq\lambda^{-1},
    \qquad \|\nabla a\|_{L^\infty}\leq CK^{1/2}.
\end{align*}
Consequently, the extension by zero of $av$ belongs to
$H^1(\bR^d)$ and satisfies
\begin{align*}
 \|av\|_{H^1(\bR^d)}\leq CK^{1/2}\|v\|_{H^1(\Omega)}.
\end{align*}
Stability estimates for \eqref{eq:dirichlet_bvp_conductivities} give
\begin{align*}
 \lambda\,\|\nabla v\|_{L^2(\Omega)}^2
 &\leq 2\,\Bigl|\int_{\bR^d} p\,av\,\diff{x}\Bigr|
 \leq 2\,\|p\|_{H^{-1}(\bR^d)}\,
 \|av\|_{H^1(\bR^d)}\\
 &\leq CK^{1/2}\,\|p\|_{H^{-1}(\bR^d)}\,
 \|\nabla v\|_{L^2(\Omega)}.
\end{align*}
Therefore,
\begin{equation}
    \|\nabla v\|_{L^2(\Omega)}\leq CK^{1/2}\,
    \|p\|_{H^{-1}(\bR^d)}.
\end{equation}
By Sobolev embedding, we conclude that
\begin{equation}
\label{eq:negative_norm_v}
    \|v\|_{L^{2^*}(\Omega)} \leq 
    C\|\nabla v\|_{L^2(\Omega)} \leq
    CK^{1/2}\|p\|_{H^{-1}(\bR^d)},
\end{equation}
where $2^*\coloneqq\frac{2d}{d-2}$.

\smallskip
\noindent\textit{Step 3: from $L^{2^*}$ to $L^\infty$.} Notice that $f$ is a compactly supported $C^{1,1}$ function on $\bR^d$ due to $\nabla{f}\in W^{1,\infty}(\bR^d)$. Let $x_0\in\bR^d$ be a maximum point of $|f|$. Replacing $f$ by $-f$ if
necessary, we may assume that $f(x_0)=\rho$. In particular,
$\nabla f(x_0)=0$. For every $x\in\bR^d$, Taylor's formula gives
\begin{align*}
    f(x) &=
    f(x_0)+\int_0^1
    \nabla f(x_0+t(x-x_0))
    \cdot(x-x_0)\,\diff{t} \\ &=
    \rho+\int_0^1
    \bigl(\nabla f(x_0+t(x-x_0))-\nabla f(x_0)\bigr)
    \cdot(x-x_0)\,\diff{t}.
\end{align*}
Since $\|D^2f\|_{L^\infty}\leq CK\rho$, we obtain
\begin{align*}
 f(x)
 \geq \rho-
 \int_0^1 CK\rho\,t\,|x-x_0|^2\,\diff{t}
 = \rho-\frac{CK\rho}{2}\,|x-x_0|^2.
\end{align*}
Taking $r_K\coloneqq cK^{-1/2}$ with $c>0$ sufficiently small, we deduce that
\begin{align*}
 f(x)\geq \rho/2,\qquad x\in B_{r_K}(x_0).
\end{align*}
Since $f\geq\rho/2>0$ on this ball and $f$ vanishes outside $\Omega$, necessarily $B_{r_K}(x_0)\subset\Omega$.
Taking the $L^{2^*}$ norm over $B_{r_K}(x_0)$ gives
\begin{equation}
\label{eq:Lp_comparison}
 \|f\|_{L^{2^*}(\Omega)}
 \geq \frac\rho2\,|B_{r_K}(x_0)|^{1/2^*}= c\, K^{-\frac{d}{2\cdot 2^*}}\rho
 =c\,K^{-\frac{d-2}{4}}\rho.
\end{equation}
On the other hand, we have $|f|=|e^{\log\sigma_1}-e^{\log\sigma_2}|\leq \lambda^{-1}|v|$, because $\sigma_1,\sigma_2\leq\lambda^{-1}$. Combining this estimate with
\eqref{eq:negative_norm_v} and
\eqref{eq:Lp_comparison}, we obtain
\begin{equation}
\label{eq:negative_norm_conductivity}
 \rho\leq CK^{d/4}\,\|p\|_{H^{-1}(\bR^d)}.
\end{equation}

\smallskip
\noindent\textit{Step 4: Fourier estimates.} We now apply Lemma~\ref{lem:quantitative_fourier_estimate} to $q_1$ and $q_2$. By \eqref{eq:potential_bounds_0} we have $\kappa\leq CK$, and $\Lambda_{q_j}=\Lambda_{\sigma_j}$. Thus, by \eqref{eq:potential_bounds}, there exists $C_1\geq 1$ such that, for every $\tau\geq C_1K$ and every $\xi\in\bR^d$ with $|\xi|\leq\tau$, we have
\begin{equation}
\label{eq:fourier_est}
 |\cF p(\xi)|
 \leq Ce^{C\tau}\varepsilon+\frac{CK^2}{\tau}\,\rho.
\end{equation}
Let $1\leq R\leq\tau$. We split the $H^{-1}$ norm of $p$ into
low and high frequencies:
\begin{align*}
 \|p\|_{H^{-1}(\bR^d)}
 &\leq C\lc\int_{|\xi|\leq R}
 \frac{|\cF p(\xi)|^2}{1+|\xi|^2}\,\diff{\xi}\rc^{1/2}
 +\frac CR\,\|p\|_{L^2(\bR^d)}.
\end{align*}
For $d\geq3$ and $R\geq1$, we have that
\begin{align*}
 \int_{|\xi|\leq R}\frac{\diff{\xi}}{1+|\xi|^2}
 \leq CR^{d-2}.
\end{align*}
Consequently, \eqref{eq:potential_bounds} and
\eqref{eq:fourier_est} yield
\begin{align*}
 \|p\|_{H^{-1}(\bR^d)}
 &\leq CR^{(d-2)/2}e^{C\tau}\varepsilon
 +C\lc\frac{K^2R^{(d-2)/2}}\tau
 +\frac KR\rc \rho.
\end{align*}
Using \eqref{eq:negative_norm_conductivity}, we obtain
\begin{equation}
\label{eq:main_absorption}
 \rho\leq C_2K^{d/4}R^{(d-2)/2}e^{C\tau}\varepsilon
 +C_2\lc\frac{K^{d/4+2}R^{(d-2)/2}}{\tau}
 +\frac{K^{d/4+1}}R\rc \rho,
\end{equation}
for some $C_2\geq\max\{1,C_1\}$. We now choose
\begin{align*}
 R\coloneqq 4C_2K^{\frac{d+4}{4}},\qquad
 \tau\coloneqq 4C_2K^{\frac d4+2}R^{\frac{d-2}2}=(4C_2)^{d/2}K^{\beta},
\end{align*}
where
\[
 \beta=\frac{d}{4}+2+\frac{(d+4)(d-2)}8
 =\frac{d^2+4d+8}{8}.
\]
Since $K\geq 1$ and $\beta\geq\frac{d+4}{4}\geq 1$, we have $\tau\geq R\geq 1$ and $\tau\geq C_1K$, and
\begin{align*}
 C_2\,\frac{K^{d/4+1}}R=\frac14,
 \qquad
 C_2\,\frac{K^{d/4+2}R^{(d-2)/2}}{\tau}=\frac14.
\end{align*}
We can therefore absorb the second term on the right-hand side
of \eqref{eq:main_absorption} and conclude that
\begin{align*}
 \rho\leq 2C_2K^{d/4}R^{(d-2)/2}
 e^{C\tau}\varepsilon.
\end{align*}
Since $K\geq1$, the polynomial factor can be absorbed into
the exponential after changing $C$. Thus
\begin{align*}
 \|\sigma_1-\sigma_2\|_{L^\infty(\Omega)}
 &\leq \exp\lc CK^\beta\rc
 \|\Lambda_{\sigma_1}-\Lambda_{\sigma_2}\|_{H^{1/2}\to H^{-1/2}},
\end{align*}
which completes the proof.
\end{proof}

\subsection{Consequences for the sample complexity}
\label{sub:consequences}
We return to the setting of Section~\ref{sec:prelim}, in particular to the real-analytic boundary assumption. The next lemma transfers the DtN estimate of Theorem~\ref{thm:smooth} to the NtD formulation used in our finite-measurement results.

\begin{lemma}\label{lem:dtn_ntd}
There exists a constant $C>0$, depending only on $\Omega$ and $\lambda$, such that, for every $\sigma_1,\sigma_2\in L^\infty_\lambda(\Omega)$,
\[
 \|\Lambda_{\sigma_1}-\Lambda_{\sigma_2}\|_{H^{1/2}\to H^{-1/2}}\leq C\,\|\Gamma_{\sigma_1}-\Gamma_{\sigma_2}\|_{H^{-1/2}_\diamond\to H^{1/2}_\diamond}.
\]
\end{lemma}
\begin{proof}
The bound follows from the identity
\begin{align*}
    \Lambda_{\sigma_1}-\Lambda_{\sigma_2}=
    \Lambda_{\sigma_1}
    \lc \Gamma_{\sigma_2}-\Gamma_{\sigma_1} \rc
    \Lambda_{\sigma_2},
\end{align*}
and the uniform boundedness of $\|\Lambda_{\sigma_j}\|_{H^{1/2}\to H^{-1/2}}$.
\end{proof}

\begin{corollary}\label{cor:smooth}
Let $d\geq 3$, let $\Omega\subset\bR^d$ be a bounded domain with real-analytic boundary, let $\Omega_0\Subset\Omega$ be an open set, and let $\lambda\in(0,1)$ and $K\geq 1$. Let $\cM\subset L^\infty_\lambda(\Omega)\cap W^{2,\infty}(\Omega)$ satisfy \eqref{eq:intro-support}, and assume that \eqref{eq:K_definition} holds for every $\sigma_1,\sigma_2\in\cM$. Then the Lipschitz stability estimate \eqref{eq:intro-full} holds with
\[
 C_{\cM}=\exp\lc CK^\beta\rc,\qquad\beta=\frac{d^2+4d+8}{8},
\]
where $C\geq 1$ depends only on $\Omega$ and $\lambda$. As a consequence, there exist constants $c,C'>0$ such that:
\begin{enumerate}[label=\textup{(\roman*)}]
 \item if $M\geq C'K^{\beta(d-1)}$, then \eqref{eq:ntd_projection} and \eqref{eq:first_finmeas} hold, where $C'$ depends only on $\Omega$, $\Omega_0$ and $\lambda$;
 \item if $h\leq cK^{-\beta}$, then, in the setting of Theorem~\ref{thm:cem},
 \[
  \|\sigma_1-\sigma_2\|_{L^{\infty}(\Omega)} \leq \exp\lc C'K^\beta\rc \|R_{\sigma_1}-R_{\sigma_2}\|,\qquad \sigma_1,\sigma_2\in\cM,
 \]
 where $c$ and $C'$ depend only on $\Omega$, $\Omega_0$, $\lambda$, $Z$, $\theta$ and $\eta$.
\end{enumerate}
\end{corollary}
\begin{proof}
By \eqref{eq:intro-support}, every $\sigma\in\cM\subset W^{2,\infty}(\Omega)$ is equal to $1$ in a neighbourhood of $\partial\Omega$. Thus, the first part follows from Theorem~\ref{thm:smooth} and Lemma~\ref{lem:dtn_ntd}; note that $C_{\cM}\geq e\geq 2$. Since $\log C_{\cM}=CK^\beta$, parts (i) and (ii) follow from Theorem~\ref{thm:steklov} and Theorem~\ref{thm:cem}, respectively, where in (ii) we have used that $C\,C_{\cM}\log C_{\cM}\leq\exp(C'K^\beta)$.
\end{proof}

\begin{remark}
If $\cM\subset 1+\cW$, where $\cW$ is a finite-dimensional subspace of $W^{2,\infty}(\Omega)$ made of functions vanishing in $\Omega\setminus\overline{\Omega_0}$, then the second condition in \eqref{eq:K_definition} is satisfied for some $K$ depending on $\cW$, since all norms on $\cW$ are equivalent. For spaces generated by functions varying at a length scale $\ell$, one typically has $K\asymp\ell^{-2}$; an example is discussed in Section~\ref{sec:example}. No optimality is asserted for the exponent $\beta$ in Theorem~\ref{thm:smooth}.
\end{remark}

\subsection{Dimension of the admissible classes}
\label{sub:dimension}
The second condition in \eqref{eq:K_definition}, when imposed on all the pairs of elements of a set $\cM$ of conductivities, forces $\cM$ to be finite-dimensional, with a dimension controlled by a power of the resolution parameter $K$. To make this precise, given $\cM\subset L^\infty(\Omega)$ and $t>0$, we define the covering number function $\cN(\cM,t)$ as the smallest number of closed balls of $L^\infty(\Omega)$ with radius $t$ whose union contains $\cM$, and we recall that the upper box-counting dimension of $\cM$ is defined by
\[
    \overline{\dim}_{B}\,\cM\coloneqq
    \limsup_{t\to0^+}\frac{\log
    \cN(\cM,t)}{\log(1/t)},
\]
see, e.g., \cite[Chapter~2]{Fal14}. The restriction $d\geq 3$ plays no role in this subsection.

\begin{proposition}[Dimension of the admissible classes]\label{prop:box_dimension}
Let $\Omega\subset\bR^d$, $d\geq 2$, be a bounded Lipschitz domain, and let $\lambda\in(0,1)$ and $K\geq 1$. Let $\cM\subset L^\infty_\lambda(\Omega)\cap W^{2,\infty}(\Omega)$ be a set of conductivities that are equal to $1$ in a neighbourhood of $\partial\Omega$, and assume that
\begin{equation}\label{eq:inverse_inequality}
 \|\sigma_1-\sigma_2\|_{W^{2,\infty}(\Omega)}\leq K\,\|\sigma_1-\sigma_2\|_{L^\infty(\Omega)},\qquad\sigma_1,\sigma_2\in\cM.
\end{equation}
Then there exist points $x_1,\dots,x_{N_K}\in\Omega$, with $N_K\leq CK^{d/2}$, where $C>0$ depends only on $\Omega$ and $d$, such that
\begin{equation}\label{eq:sampling}
 \|\sigma_1-\sigma_2\|_{L^\infty(\Omega)}\leq 2\max_{i=1,\dots,N_K}|\sigma_1(x_i)-\sigma_2(x_i)|,\qquad\sigma_1,\sigma_2\in\cM.
\end{equation}
As a consequence, for every $t>0$,
\begin{equation}
\label{eq:box_dimension}
    \cN(\cM,t)\leq\Bigl(1+\frac{2}{\lambda\,t}\Bigr)^{N_K},
\end{equation}
which implies that
\begin{align*}
    \overline{\dim}_{B}\,\cM\leq N_K\leq CK^{d/2}.
\end{align*}
\end{proposition}
\begin{proof}
Let $r_K\coloneqq c_0K^{-1/2}$, where $c_0\in(0,1]$ is a constant depending only on $d$, to be chosen below, and let $\{x_1,\dots,x_{N_K}\}$ be a maximal $N_k$-discrete subset of $\Omega$, namely a maximal subset of $\Omega$ for which $|x_i-x_j|\geq r_K$ ($i\neq j$). By maximality, it is also an $r_K$-net. Moreover, the balls $B_{r_K/2}(x_i)$ are pairwise disjoint and are contained in $\Omega'\coloneqq\{x\in\bR^d\colon\operatorname{dist}(x,\Omega)<1\}$, and so
\[
 N_K\leq\frac{|\Omega'|}{|B_{r_K/2}(0)|}=C\,K^{d/2}.
\]
Let now $\sigma_1,\sigma_2\in\cM$ with $\sigma_1\neq\sigma_2$, and set $f\coloneqq\sigma_1-\sigma_2$ and $\rho\coloneqq\|f\|_{L^\infty(\Omega)}>0$. The function $f$ is continuous and vanishes in a neighbourhood of $\partial\Omega$, and so $|f|$ attains its maximum at a point $x_0\in\Omega$. The first part of Step~3 of the proof of Theorem~\ref{thm:smooth}, which uses only \eqref{eq:inverse_inequality} and is valid in any dimension, shows that, if $c_0$ is sufficiently small, then
\begin{equation}\label{eq:plateau}
 |f(x)|\geq\frac\rho2,\qquad x\in B_{r_K}(x_0).
\end{equation}
Since $|x_i-x_0|<r_K$ for at least one of the points $x_i$, \eqref{eq:plateau} yields \eqref{eq:sampling}.

We now prove \eqref{eq:box_dimension}. By \eqref{eq:sampling}, the sampling map
\[
 S\colon\cM\to\bR^{N_K},\qquad S(\sigma)\coloneqq\bigl(\sigma(x_1),\dots,\sigma(x_{N_K})\bigr),
\]
satisfies
\[
 \tfrac12\,\|\sigma_1-\sigma_2\|_{L^\infty(\Omega)}\leq\|S(\sigma_1)-S(\sigma_2)\|_{\ell^\infty}\leq\|\sigma_1-\sigma_2\|_{L^\infty(\Omega)},\qquad\sigma_1,\sigma_2\in\cM,
\]
namely, it is a bi-Lipschitz map between $\cM$ and its image, which is contained in the cube $[\lambda,\lambda^{-1}]^{N_K}$. In particular, by standard properties of covering numbers, we conclude that
\begin{align*}
    \cN(\cM,t) \leq \cN([\lambda,\lambda^{-1}]^{N_k},t/2) \leq
    \lc 1+\frac{2}{\lambda t} \rc^{N_K},
\end{align*}
which concludes the proof.
\end{proof}

\begin{remark}\label{rem:dimension}
Proposition~\ref{prop:box_dimension} shows that the resolution parameter $K$ controls the number of degrees of freedom of the classes considered in Theorem~\ref{thm:smooth} and Corollary~\ref{cor:smooth}, as $\overline{\dim}_{B}\,\cM\leq N_K\leq CK^{d/2}$. Such bound is attained, up to the value of the constant, by the family $\cM_N$ considered in the next section, for which $K\asymp N^{2/d}$: among the $N$-dimensional sets satisfying \eqref{eq:K_definition}, this family has essentially the smallest possible resolution parameter.
\end{remark}

\subsection{Example: mollified piecewise constant conductivities}
\label{sec:example}
In this section we prove Theorem~\ref{thm:example}. We recall that $Q_0\subset\Omega_0$ is a closed cube of side $\ell_0$, divided into $N=n^d$ congruent closed cubes $Q_1,\dots,Q_N$ of side $\ell\coloneqq\ell_0/n=\ell_0N^{-1/d}$ with centres $x_1,\dots,x_N$, that $\chi\in C^\infty_c\bigl((-\frac12,\frac12)^d\bigr)$ satisfies $0\leq\chi\leq 1$ and $\max\chi=1$, and that $\chi_i(x)=\chi((x-x_i)/\ell)$, so that $\chi_i$ is supported in the interior of $Q_i$.

\begin{proof}[Proof of Theorem~\ref{thm:example}]
We verify that $\cM_N$ satisfies the assumptions of Corollary~\ref{cor:smooth} with
\begin{equation}\label{eq:K_example}
 K\coloneqq C_*N^{2/d},\qquad C_*\coloneqq\lambda^{-2}\bigl(1+\|\chi\|_{W^{2,\infty}(\bR^d)}\bigr)\max\{1,\ell_0^{-2}\}.
\end{equation}
Let $\sigma=1+\sum_ic_i\chi_i$ and $\sigma'=1+\sum_ic_i'\chi_i$ be two elements of $\cM_N$. Since the functions $\chi_i$ have pairwise disjoint supports, contained in $Q_0\subset\Omega_0$, and $0\leq\chi_i\leq 1$, at every point of $\Omega$ the value of $\sigma$ lies between $1$ and $1+c_i$ for some $i$, and so $\sigma\in L^\infty_\lambda(\Omega)$; moreover, $\sigma=1$ in $\Omega\setminus Q_0$, and so \eqref{eq:intro-support} holds. For $|\alpha|\leq 2$ we have $\ell^{-|\alpha|}\leq\max\{1,\ell_0^{2}\}\,\ell^{-2}=\max\{1,\ell_0^{-2}\}N^{2/d}$, because $\ell\leq\ell_0$. Therefore, using that $|c_i|\leq\lambda^{-1}$,
\begin{align*}
 \|\sigma\|_{W^{2,\infty}(\Omega)}\leq 1+\lambda^{-1}\max_{|\alpha|\leq 2}\ell^{-|\alpha|}\|\partial^\alpha\chi\|_{L^\infty}\leq\lambda K\leq K\|\sigma\|_{L^\infty(\Omega)}.
\end{align*}
Similarly, since $\max\chi=1$ we have $\|\sigma-\sigma'\|_{L^\infty(\Omega)}=\max_i|c_i-c_i'|$, and so
\begin{align*}
 \|\sigma-\sigma'\|_{W^{2,\infty}(\Omega)}=\max_i|c_i-c_i'|\,\max_{|\alpha|\leq 2}\ell^{-|\alpha|}\|\partial^\alpha\chi\|_{L^\infty}\leq K\|\sigma-\sigma'\|_{L^\infty(\Omega)}.
\end{align*}
Hence every pair in $\cM_N$ satisfies the two bounds in \eqref{eq:K_definition} with the same $K$ from \eqref{eq:K_example}. By Corollary~\ref{cor:smooth}, the Lipschitz stability estimate \eqref{eq:intro-full} holds for $\cM_N$ with
\[
    C_{\cM_N}=\exp\lc CK^\beta\rc=\exp\bigl(C\,C_*^\beta\,N^{2\beta/d}\bigr),
\]
which proves (i). Moreover, we have $K^{\beta(d-1)}=C_*^{\beta(d-1)}N^{2\beta(d-1)/d}=C_*^{\beta(d-1)}N^{\gamma_d}$ and $K^{-\beta}=C_*^{-\beta}N^{-2\beta/d}$, and so (ii) and (iii) follow from parts (i) and (ii) of Corollary~\ref{cor:smooth}, respectively. The last statement in (iii) follows from Remark~\ref{rem:electrodes}, since $h^{-(d-1)}\asymp N^{2\beta(d-1)/d}=N^{\gamma_d}$ when $h\asymp N^{-2\beta/d}$.
\end{proof}

\section*{AI statement}
The ideas and results of this paper are due to the authors. Claude was used to draft parts of the manuscript, starting from  a preliminary version written by the authors, and to check the arguments. In this process, it also pointed out some additional observations, notably Remark~\ref{rem:lower_bound}. All the content of the paper has been reviewed and verified by the authors, who take full responsibility for it.

\section*{Acknowledgements}
The research was supported in part by the MIUR Excellence Department Project awarded to Dipartimento di Matematica, Università di Genova, CUP D33C23001110001. Co-funded by the European Union (ERC, SAMPDE, 101041040). Views and opinions expressed are however those of the authors only and do not necessarily reflect those of the European Union or the European Research Council. Neither the European Union nor the granting authority can be held responsible for them. G.S.A., A.F. and M.S. are members of the ``Gruppo Nazionale per l’Analisi Matematica, la Probabilità e le loro Applicazioni'', of the ``Istituto Nazionale di Alta Matematica''. A.F. gratefully acknowledges support by the Deutsche Forschungsgemeinschaft (DFG, German Research Foundation) through the Leibniz prize, and under Germany’s 
Excellence Strategy – EXC-2047/1 – 390685813.

\bibliographystyle{alpha}
\bibliography{calderon_merged_v3}

\end{document}